\documentclass[11pt]{article}
\usepackage[a4paper,margin=25mm]{geometry}
\usepackage[T1]{fontenc}
\usepackage{lmodern,microtype}
\usepackage{amsmath,amssymb,amsthm,mathtools,mathrsfs}
\usepackage{enumitem,xcolor}
\usepackage[colorlinks=true,linkcolor=blue!45!black,citecolor=blue!45!black,urlcolor=blue!45!black]{hyperref}
\hypersetup{pdftitle={Monotonicity formulas for conformal p-Green functions on Riemannian manifolds with positive Ricci curvature},pdfauthor={Yu-Zhao Wang}}
\numberwithin{equation}{section}
\newtheorem{theorem}{Theorem}[section]
\newtheorem{proposition}[theorem]{Proposition}
\newtheorem{lemma}[theorem]{Lemma}
\theoremstyle{definition}

\theoremstyle{remark}

\DeclareMathOperator{\Ric}{Ric}
\DeclareMathOperator{\diver}{div}
\DeclareMathOperator{\tr}{tr}
\DeclareMathOperator{\diam}{diam}
\newcommand{\dd}{\,d\mu}
\newcommand{\da}{\,d\sigma}
\newcommand{\A}{\mathsf A}
\newcommand{\Hh}{\mathcal H}
\newcommand{\omegaN}{\omega_{n-1}}

\allowdisplaybreaks[2]
\title{\bfseries Monotonicity formulas for conformal $p$-Green functions on Riemannian manifolds with positive Ricci curvature}
\author{Yu-Zhao Wang}
\date{}

\begin{document}
\maketitle

\begin{abstract}
Let $(M^n,g)$ be a closed, connected Riemannian manifold with
$n\geq 3$ and $\operatorname{Ric}\geq (n-1)kg$ for some $k>0$.
For $1<p<n$, we prove a sharp gradient estimate and three
elliptic monotonicity formulas for normalized conformal
$p$-Green functions. The derivatives of the monotone quantities
are weighted integrals of a nonnegative defect involving the
Hessian and Ricci curvature. Varying the exponent in the
level-set integrals gives a one-parameter extension of all three
formulas, with exact identities for every $\beta\geq(n-p)/(n-1)$,
including the endpoint. Equality in the gradient estimate at one
point away from the pole characterizes the round sphere of
sectional curvature $k$. The same rigidity holds if a sublevel
defect integral vanishes at an interior radius. For $p=2$, the
corresponding quantities and identities agree with those of Manea
when written in the same radial variable. Setting $k=0$ in the
differential identities recovers the author's $p$-Green monotonicity formulas
under nonnegative Ricci curvature.

\vspace{3mm}


\vspace{3mm}


\end{abstract}

\section{Introduction}

For the normalized positive Green function on a complete
nonparabolic manifold with nonnegative Ricci curvature, Colding
\cite{Colding} proved three monotonicity formulas. These formulas
express derivatives of level-set quantities as integrals of
nonnegative Hessian and curvature terms. Colding and Minicozzi
\cite{CM} extended this approach by varying the gradient exponent
in the integrals. Related estimates appear in their work on
uniqueness of tangent cones for Einstein manifolds \cite{CMTangent}.
See \cite{CMMono} for further applications.

On a closed manifold with $\Ric\geq(n-1)kg$ and $k>0$,
Manea \cite{Manea} considered the Green function of
$-\Delta+n(n-2)k/4$. He proved a sharp gradient estimate and
monotonicity formulas with equality on the round sphere.
In his proof a quadratic function of the Green radius gives
the Hessian defect. The potential in the equation adds a volume
term to the level-set average.

In a recent work \cite{Wang}, the author derived three elliptic monotonicity
formulas for $p$-Green functions under nonnegative Ricci curvature.
For $1<p<n$, the fundamental-solution homogeneity suggests
$b=G^{-(p-1)/(n-p)}$. The power $b^{p/(p-1)}$ gives an anisotropic
trace-free Hessian, while the linearization at $G$ gives the product
identity adapted to flux integration. These two calculations yield
the three monotonicity formulas with a common defect and give a new proof of the sharp global
gradient estimate $|\nabla b|\leq1$. Mari--Rigoli--Setti obtained
this estimate and its Euclidean rigidity through comparison with a model
$p$-Green kernel \cite[Theorem~2.22]{MRS}; see also the corrected
hypotheses in \cite{MRScorr}. For local gradient
estimates for positive $p$-harmonic functions, see \cite{KN,WZ}.

The purpose of this paper is to extend these results to the
positive Ricci curvature setting. The spherical model selects the equation
\begin{equation}\label{eq:G-intro}
 \Delta_pG=\frac{(n-p)(n+p-2)k}{4(p-1)}G|\nabla G|^{p-2}
 \quad\hbox{on }M\setminus\{o\},
\end{equation}
Here $\Delta_pu=\diver(|\nabla u|^{p-2}\nabla u)$.
When $\Ric=(n-1)kg$, its coefficient agrees with the one in the
conformal $p$-Laplace equation of Liu--Ma--Qing--Zhong \cite{LMQZ}.
We use \eqref{eq:G-intro} as the constant-coefficient comparison
equation under the Ricci lower bound. The term ``conformal
$p$-Green function'' will refer to the normalized singular solutions
specified below; the Schouten-tensor calculation in
Section~\ref{sec:conformal} explains the conformal interpretation.

The contribution of this paper is the exact spherical defect
structure for the nonlinear equation \eqref{eq:G-intro}. We use
$s=G^{-(p-1)/(n-p)}$ and retain $v=s^q$, $q=p/(p-1)$, as the
main potential. Its anisotropic trace-free Hessian requires a
curvature correction that makes the tensor vanish on the sphere.
The full linearization at $G$ accounts for the
\emph{gradient-dependent potential} in the equation and yields
the product identity behind the sharp spherical gradient estimate.
When this identity is written in radius divergence form, a signed
radial Hessian term proportional to $k(p-2)$ remains. We integrate
that term explicitly to construct a corrected level-set quantity.
Its derivatives give all three monotonicity formulas with the
same nonnegative Hessian and Ricci defect.

The additional exponent leads to a family for
$\beta\geq(n-p)/(n-1)$. Positive curvature retains a positive
weight for the full tensor square even at the endpoint, which
allows us to include the endpoint and identify its spherical
equality case. We also verify the correspondence of the
quantities, defect densities, and coefficients with Manea's
formulas at $p=2$ \cite{Manea}, and with the nonnegative-curvature
$p$-Green formulas at $k=0$ \cite{Wang}. The radial correction
vanishes in both specializations. These exact identities for the
spherical comparison equation are the main advance beyond the
ordinary $p$-harmonic model comparisons discussed above.

Throughout the paper, $(M^n,g)$ is smooth, closed, and connected,
$o\in M$ is fixed, and
\begin{equation}\label{eq:ric}
 n\geq3,\qquad 1<p<n,\qquad \Ric\geq(n-1)kg,\qquad k>0.
\end{equation}
We use the constants
\begin{equation}\label{eq:constants}
 a=\frac{n-p}{p-1},\qquad q=\frac p{p-1},\qquad
 \Lambda=\frac{a(n+p-2)k}{4}.
\end{equation}
Appendix~\ref{app:construction} proves the following
existence, uniqueness, and regularity result.

\begin{proposition}[The normalized singular solution]
\label{prop:construction}
There is a unique positive viscosity solution $G$ of
\begin{equation}\label{eq:normalized}
 -\Delta G-(p-2)
       \frac{\nabla^2G(\nabla G,\nabla G)}{|\nabla G|^2}
       +\Lambda G=0\quad\text{on }M\setminus\{o\},
\end{equation}
with $\rho^aG\to1$ as $\rho=d(o,\cdot)\downarrow0$.
At zero gradient the equation is interpreted using its
semicontinuous envelopes over unit directions, as specified in
Appendix~\ref{app:viscosity}. The function $G$ is
$C^{1,\alpha}_{\mathrm{loc}}$ for some $\alpha>0$, is smooth on
$\{|\nabla G|>0\}$, and has the following properties.
\begin{enumerate}[label=\textup{(\roman*)},leftmargin=2em]
\item Comparison holds on relatively compact domains avoiding $o$.
\item For $0<\varepsilon\leq1$ there are smooth positive functions $G_\varepsilon$ on
$M\setminus\{o\}$ satisfying
\begin{equation}\label{eq:regularized}
 \diver\bigl((\varepsilon^2+|\nabla G_\varepsilon|^2)^{(p-2)/2}
       \nabla G_\varepsilon\bigr)
 =\Lambda G_\varepsilon
       (\varepsilon^2+|\nabla G_\varepsilon|^2)^{(p-2)/2}.
\end{equation}
As $\varepsilon\downarrow0$, they converge to $G$ locally in $C^1$,
and locally in $C^2$ on $\{|\nabla G|>0\}$.
\item For every $0<\sigma<\min\{2,a\}$, the radius $s=G^{-1/a}$ satisfies
\begin{equation}\label{eq:pole}
 \frac{s}{\rho}=1+O(\rho^\sigma),\qquad
 |\nabla s-\nabla\rho|=O(\rho^\sigma),\qquad
 \left|\frac12\nabla^2s^2-g\right|=O(\rho^\sigma).
\end{equation}
\end{enumerate}
We call $G$ the normalized conformal $p$-Green function with pole $o$.
\end{proposition}

The normalized equation specifies the tests at critical points.
It agrees with Manea's linear equation at $p=2$. For $p>2$,
positive constants satisfy the unnormalized equation
\eqref{eq:G-intro}. The proper zeroth-order term in
\eqref{eq:normalized} selects the comparison problem.
The approximations $G_\varepsilon$ give the weighted estimates
near critical points in Section~\ref{sec:critical}.

Let $s=G^{-1/a}$ be the Green radius, with $s(o)=0$ by
continuous extension. Put $v=s^q$ and define
\begin{equation}\label{eq:basic}
 Q:=|\nabla s|^2+\frac{k}{4}s^2.
\end{equation}
At points where $\nabla s\ne0$, put
\[
 \nu=\frac{\nabla s}{|\nabla s|},\qquad
 \A:=I+(p-2)\nu\otimes\nu.
\]
Thus $\A$ has eigenvalues $p-1,1,\ldots,1$ and trace $n+p-2$.
In contractions with covariant tensors we write
$\A^{ij}=g^{ij}+(p-2)\nu^i\nu^j$; $\A^{-1}$ denotes its
covariant inverse, so $\A^{ij}(\A^{-1})_{ij}=n$.
For a symmetric tensor $S$ and a covector $\xi$, set
\begin{equation}\label{eq:norms}
 \begin{gathered}
 \tr_{\A}S=\A^{ij}S_{ij},\qquad
  |\xi|_{\A}^2=\A^{ij}\xi_i\xi_j,\\
  |S|_{\A,g}^2=\A^{ij}g^{k\ell}S_{ik}S_{j\ell},\qquad
 |S|_{\A,\A}^2=\A^{ij}\A^{k\ell}S_{ik}S_{j\ell}.
 \end{gathered}
\end{equation}
The curvature-corrected anisotropic Hessian of $s^q$ is
\begin{align}\label{eq:B-curvature}
 B_{p,k}:=\left(|\nabla v|^{p-2}\nabla^2v
                     -\frac{\Delta_pv}{n}\A^{-1}\right)
 +\frac{q^{p-1}ks^2}{4}|\nabla s|^{p-2}
                       \left(g-\frac{n+p-2}{n}\A^{-1}\right),
\end{align}
which has zero $\A$-trace: $\tr_{\A}B_{p,k}=0$.
At $k=0$ this is exactly the tensor of \cite{Wang}, with $s=b$.
The last term vanishes identically when $p=2$. To express the
spherical geometry, we define the tensor
\begin{equation}\label{eq:T}
 T:=\frac12\nabla^2s^2-
                         \left(|\nabla s|^2-\frac{k}{4}s^2\right)g.
\end{equation}
Section~\ref{sec:conformal} proves
\[
 B_{p,k}=q^{p-1}|\nabla s|^{p-2}T,\qquad
 \tr_{\A}B_{p,k}=\tr_{\A}T=0.
\]
Both tensors $B_{p,k}$ and $T$ vanish on the spherical model. The normalization
of $B_{p,k}$ agrees with the flat case, and $T$ has a direct
expression in terms of the Schouten tensors.

For the positivity and integrability arguments, write
\begin{equation}\label{eq:H}
 \Hh:=\frac{|\nabla s|^2}{Q}|T|_{\A,\A}^2
       +\frac{ks^2}{4Q}|T|_{\A,g}^2
       +s^2(\Ric-(n-1)kg)(\nabla s,\nabla s).
\end{equation}
We normalize the complete defect density to agree with \cite{Wang}:
\begin{align}\label{eq:defect}
 \mathcal D_{p,k}
 :={}&\left(\frac{Q}{|\nabla s|^2}\right)^{\frac p2-1}
       \bigg[\frac{|\nabla s|^2}{Q}|B_{p,k}|_{\A,\A}^2
              +\frac{ks^2}{4Q}|B_{p,k}|_{\A,g}^2
       +|\nabla v|^{2p-4}
                  (\Ric-(n-1)kg)(\nabla v,\nabla v)\bigg]\notag\\
 ={}&q^{2p-2}|\nabla s|^{p-2}Q^{\frac p2-1}\Hh.
\end{align}
Under \eqref{eq:ric}, $\Hh$ and $\mathcal D_{p,k}$ are
nonnegative. The second expression is used to estimate the
density near critical points.

Let $\mathscr L_G$ denote the full linearization at $G$ of
$u\mapsto\Delta_pu-\Lambda u|\nabla u|^{p-2}$:
\begin{align}\label{eq:full-linearization}
 \mathscr L_G\phi:=\diver(|\nabla G|^{p-2}\A\nabla\phi)
       -\Lambda|\nabla G|^{p-2}\phi-\Lambda(p-2)G|\nabla G|^{p-4}
                              \langle\nabla G,\nabla\phi\rangle.
\end{align}
The relation between the coefficients in $G$ and in the radius $s$ is
\begin{equation}\label{eq:weight}
 G^2|\nabla G|^{p-2}=a^{p-2}s^{2-n-a}|\nabla s|^{p-2}.
\end{equation}

\begin{theorem}[Basic defect identities]\label{thm:intro-identities}
For the solution $G$ in Proposition~\ref{prop:construction}, on $\{|\nabla s|>0\}$ one has
\begin{equation}\label{eq:B-product}
 \mathscr L_G(GQ^{\frac p2})
       =(p-1)a^{p-2}q^{3-2p}s^{-n}\mathcal D_{p,k}\geq0.
\end{equation}
Equivalently,
\begin{equation}\label{eq:positive-operator}
\mathscr L_G(GQ^{\frac p2})
       =\frac p{s^2}G|\nabla G|^{p-2}Q^{\frac p2-1}\Hh\geq0.
\end{equation}
The corresponding radius divergence identity is
\begin{align}\label{eq:master-p}
 \diver\bigl(s^{2-n-a}|\nabla s|^{p-2}\A\nabla Q^{p/2}\bigr)
 ={}&(p-1)q^{3-2p}s^{-n-a}\mathcal D_{p,k}\notag\\
 &-\frac{p(p-2)(n+p-2)k}{4}
          s^{2-n-a}|\nabla s|^{p-2}Q^{p/2-1}T(\nu,\nu).
\end{align}
The radius divergence identity \eqref{eq:master-p} extends to
$M\setminus\{o\}$ in distributions, with locally integrable densities.
Its proof across the critical set is given in Section~\ref{sec:critical}.
\end{theorem}

The product identity has the same coefficient as its flat
counterpart. It gives the sharp comparison estimate. The signed
term in \eqref{eq:master-p} determines the additional curvature
correction needed for the monotonicity formulas.

\begin{theorem}[Sharp spherical comparison]\label{thm:intro-gradient}
Let $G$ be the solution in Proposition~\ref{prop:construction}.
For every $x\in M$,
\begin{equation}\label{eq:intro-gradient}
 s(x)\leq\frac{2}{\sqrt{k}}\sin\frac{\sqrt{k}\,d(o,x)}2.
\end{equation}
On $M\setminus\{o\}$,
\begin{equation}\label{gradient2}
 |\nabla s|^2+\frac{ks^2}{4}\leq1.
\end{equation}
The inequality \eqref{gradient2} is equivalent to
\begin{equation}\label{eq:intro-G-gradient}
 |\nabla G|^2+\frac{a^2k}{4}G^2\leq a^2G^{2+\frac 2a}.
\end{equation}
Equality in \eqref{gradient2}
at one point of $M\setminus\{o\}$ holds if and only if $(M,g)$
is the round sphere of sectional curvature $k$ and
$G=(2k^{-1/2}\sin(\sqrt{k}\rho/2))^{-a}$.
\end{theorem}

Write $\omegaN=|\mathbb S^{n-1}|$. For $0<r<\max_Ms$, define
\begin{align}
 A(r)&:=r^{1-n}\int_{s=r}|\nabla s|^{p-1}Q^{\frac p2}\da
       +\frac{(n+p-2)k}{4}\int_{s<r}s^{2-n}|\nabla s|^{p-2}Q^{\frac p2}\dd,
       \label{eq:A}\\
 K(r)&:=-\frac{p(p-2)(n+p-2)k}{4a(p-1)}
       \int_M\min\{r,s\}^{a}s^{2-n-a}|\nabla s|^{p-2}Q^{\frac p2-1}
                   T(\nu,\nu)\dd,\label{eq:K-geometric}\\
 \widehat A(r)&:=A(r)+K(r),\\
 \widehat V(r)&:=r^{-n}\int_0^r t^{n-1}\widehat A(t)\,dt.
       \label{eq:corrected}
\end{align}
All volume integrals omit the pole. Densities initially defined on
$\{|\nabla s|>0\}$ are extended by zero on the critical set; the estimates
in Section~\ref{sec:critical} justify this convention. Surface integrals are taken over the regular part of each level
and are initially defined for almost every level. The theorem below
specifies the representatives of the resulting functions of $r$.

The potential in the equation gives the volume term in $A$.
The derivative of $K$ cancels the radial Hessian term in
\eqref{eq:master-p}. We normalize it by $K(0)=0$.
Section~\ref{sec:monotonicity} also expresses $K$ using only $s$
and $\nabla s$.

\begin{theorem}[Three elliptic monotonicity formulas]
\label{thm:intro-monotonicity}
For the solution $G$ in Proposition~\ref{prop:construction}, $A$ and $K$ have locally
absolutely continuous representatives, and
$\widehat A\in W^{2,1}_{\rm loc}(0,\max_Ms)$, hence
$\widehat A\in C^1(0,\max_Ms)$. By continuous extension,
$\widehat A(0)=\omegaN$ and $\widehat V(0)=\omegaN/n$.
For every $0<r<\max_Ms$,
\begin{align}
 [\widehat A-(n+a)\widehat V]'(r)
 &=q^{3-2p}r^{-n-1}\int_{s<r}\mathcal D_{p,k}\dd,
       \label{eq:intro-M1}\\
 [r^{-a}(\widehat A-\omegaN)]'(r)
 &=q^{3-2p}r^{-a-1}\int_{s<r}s^{-n}\mathcal D_{p,k}\dd,
       \label{eq:intro-M2}
\end{align}
where $\mathcal D_{p,k}$ is defined in \eqref{eq:defect}.
For $0<r_1<r_2<\max_Ms$,
\begin{equation}\label{eq:intro-M3}
 [t^{1-a}\widehat A'(t)]_{r_1}^{r_2}
 =q^{3-2p}\int_{r_1<s<r_2}s^{-n-a}\mathcal D_{p,k}\dd.
\end{equation}
Moreover,
\begin{equation}\label{eq:intro-tail}
 \widehat A'(r)=-q^{3-2p}r^{a-1}
                  \int_{s>r}s^{-n-a}\mathcal D_{p,k}\dd.
\end{equation}
All displayed integrals are finite. The functions $\widehat A$
and $\widehat V$ are nonincreasing. The functions
$\widehat A-(n+a)\widehat V$, $r^{-a}(\widehat A-\omegaN)$, and
$r^{1-a}\widehat A'$ are nondecreasing. Vanishing of either
sublevel defect integral in \eqref{eq:intro-M1} or
\eqref{eq:intro-M2} at an interior radius characterizes the
round sphere of sectional curvature $k$.
\end{theorem}

On the sphere, $K=0$, $\widehat A=\omegaN$, and
$\widehat V=\omegaN/n$. The coefficient
$n+a=p(n-1)/(p-1)$ agrees with the coefficient in \cite{Wang}
and equals $2(n-1)$ when $p=2$. The rigidity assertion uses the defect on a sublevel set,
which contains a neighborhood of the pole.

The same construction allows an additional exponent. Define
\begin{equation}\label{eq:Hbeta}
 \Hh_\beta:=\Hh+(\beta-p)\frac{|\nabla s|^2}{Q}|T(\nu,\cdot)|_{\A}^2.
\end{equation}
Use the same normalization for its integration density:
\begin{equation}\label{eq:D-beta}
 \mathcal D_{p,k}^{(\beta)}
 =q^{2p-2}|\nabla s|^{p-2}Q^{\frac{\beta}2-1}\Hh_\beta,
 \qquad \mathcal D_{p,k}^{(p)}=\mathcal D_{p,k}.
\end{equation}
Let $A_\beta,K_\beta,\widehat A_\beta,\widehat V_\beta$ be
given by \eqref{eq:A}--\eqref{eq:corrected}, with $Q^{p/2}$
replaced by $Q^{\frac{\beta}2}$ in $A$, and $pQ^{\frac p2-1}$ replaced
by $\beta Q^{\frac{\beta}2-1}$ in $K$.

\begin{theorem}[A family of monotonicity formulas]\label{thm:intro-beta}
Let $G$ be the solution in Proposition~\ref{prop:construction}.
For every $\beta\geq\frac{n-p}{n-1}$ the defect $\Hh_\beta$ is nonnegative.
All regularity, derivative, and rigidity conclusions of
Theorem~\ref{thm:intro-monotonicity} apply to
$A_\beta,K_\beta,\widehat A_\beta,\widehat V_\beta$, respectively.
The derivative formulas use the density
$\tfrac\beta p q^{3-2p}\mathcal D_{p,k}^{(\beta)}$ in place of
$q^{3-2p}\mathcal D_{p,k}$.
For the alternative volume average
\begin{equation}\label{eq:alternative-volume}
 \widetilde V_\beta(r)=r^{2-n}\int_0^r
                          t^{n-3}\widehat A_\beta(t)\,dt,
\end{equation}
one also has, for every $0<r<\max_Ms$,
\begin{equation}\label{eq:intro-alternative}
 [\widehat A_\beta-(n+a-2)\widetilde V_\beta]'(r)
 =\frac{\beta}{p-1}r^{1-n}\int_{s<r}
       s^{-2}|\nabla s|^{p-2}Q^{\beta/2-1}\Hh_\beta\dd\geq0.
\end{equation}
The function $\widetilde V_\beta$ is nonincreasing and has pole
limit $\omegaN/(n-2)$. Vanishing of the derivative in
\eqref{eq:intro-alternative} at one positive radius also characterizes
the round sphere.
\end{theorem}

The choice $\beta=p$ recovers the fixed-exponent formulas.
Lemma~\ref{lem:beta} proves that $(n-p)/(n-1)$ is the sharp
threshold for uniform nonnegativity of the algebraic defect.
The average $\widetilde V_\beta$ uses the weight $t^{n-3}$
and agrees with the convention of Colding and Minicozzi and
of Manea.

Section~\ref{sec:conformal} proves the defect identities.
Section~\ref{sec:critical} proves the sharp gradient estimate
and justifies integration through the critical set.
Sections~\ref{sec:monotonicity} and \ref{sec:beta} prove the
monotonicity formulas. Section~\ref{sec:scope} treats the
cases $p=2$ and $k=0$ and describes the geometry when the
defect vanishes.

\section{The curvature-corrected Bochner identity}
\label{sec:conformal}

Write $G=s^{-a}$ and $v=s^q$ with $q=p/(p-1)$. All the differential identities in this
section are taken where $\nabla s\ne0$, except where a smooth extension
is stated.

\paragraph{The equation for the radius.}
From $(a+1)(p-1)=n-1$ we have
$(a+1)(p-2)+a=n-2$. Therefore
\begin{align}
 \nabla G&=-as^{-a-1}\nabla s,\notag\\
 |\nabla G|^{p-2}\nabla G
   &=-a^{p-1}s^{1-n}|\nabla s|^{p-2}\nabla s,\label{eq:G-flux}\\
 G|\nabla G|^{p-2}
   &=a^{p-2}s^{2-n}|\nabla s|^{p-2}.\notag
\end{align}
Insert these expressions into $\Delta_pG=\Lambda G|\nabla G|^{p-2}$
and divide by $-a^{p-1}$. Since $\Lambda/a=(n+p-2)k/4$, this gives
\begin{equation}\label{eq:radius-flux}
 \diver(s^{1-n}|\nabla s|^{p-2}\nabla s)
 =-\frac{(n+p-2)k}{4}s^{2-n}|\nabla s|^{p-2}.
\end{equation}
The left side is
$s^{1-n}\Delta_ps+(1-n)s^{-n}|\nabla s|^p$. Thus
\begin{equation}\label{eq:s-divergence}
 \Delta_ps=(n-1)\frac{|\nabla s|^p}{s}
              -\frac{(n+p-2)k}{4}s|\nabla s|^{p-2}.
\end{equation}
For $\alpha>0$, the composition rule therefore reads
\begin{align*}
 \Delta_p(s^\alpha)
 &=\alpha^{p-1}s^{(\alpha-1)(p-1)}
       \left(\Delta_ps+\frac{(\alpha-1)(p-1)}{s}|\nabla s|^p\right)\\
 &=\alpha^{p-1}s^{(p-1)\alpha-p}
       \left[\bigl(n-p+(p-1)\alpha\bigr)|\nabla s|^p
          -\frac{(n+p-2)ks^2}{4}|\nabla s|^{p-2}\right].
\end{align*}
At $\alpha=q$, the factor $s^{(p-1)\alpha-p}$ equals $1$.
Also $p(q-1)=q$. Thus
\begin{align}\label{eq:v-relations}
 \Delta_pv=&q^{p-1}\left[n|\nabla s|^p
       -\frac{(n+p-2)k}{4}s^2|\nabla s|^{p-2}\right],\\
 |\nabla v|^p=&q^pv|\nabla s|^p.\label{eq:v-relations2}
\end{align}
They reduce to the corresponding relations for $b^q$ in
\cite{Wang} when $k=0$.

\paragraph{The Hessian tensor and the spherical model.}
Since $\Delta_ps=|\nabla s|^{p-2}\tr_{\A}\nabla^2s$ and
$\tr_{\A}(ds\otimes ds)=(p-1)|\nabla s|^2$, we have
\begin{align}
 \tr_{\A}\left(\tfrac12\nabla^2s^2\right)
 &=s\tr_{\A}\nabla^2s+(p-1)|\nabla s|^2\notag\\
 &=(n+p-2)\left(|\nabla s|^2-\frac{ks^2}{4}\right).\label{eq:s-v}
\end{align}
This proves $\tr_{\A}T=0$. The inverse matrix is
$\A^{-1}=g+(q-2)\nu^\flat\otimes\nu^\flat$ since $q-1=1/(p-1)$.
Using \eqref{eq:T}, the Hessian of $v$ becomes
\begin{align}\label{eq:Hess-v-T}
 \nabla^2v
 &=q s^{q-2}\left[\tfrac12\nabla^2s^2+(q-2)ds\otimes ds\right]\notag\\
 &=q s^{q-2}\left[T+|\nabla s|^2\A^{-1}-\frac{ks^2}{4}g\right].
\end{align}
Here $|\nabla v|^{p-2}=q^{p-2}s^{2-q}|\nabla s|^{p-2}$.
Multiplying \eqref{eq:Hess-v-T} by $|\nabla v|^{p-2}$ and subtracting
$(\Delta_pv/n)\A^{-1}$ gives
\begin{align*}
 |\nabla v|^{p-2}\nabla^2v-\frac{\Delta_pv}{n}\A^{-1}
=q^{p-1}|\nabla s|^{p-2}
    \left[T-\frac{ks^2}{4}
       \left(g-\frac{n+p-2}{n}\A^{-1}\right)\right].
\end{align*}
In particular the curvature correction in \eqref{eq:B-curvature} yields
\begin{equation}\label{eq:B-T}
 B_{p,k}=q^{p-1}|\nabla s|^{p-2}T,\qquad \tr_{\A}B_{p,k}=0.
\end{equation}

On the round sphere of sectional curvature $k$, let $\rho$
be the distance from the pole. The model radius satisfies
\begin{equation}\label{eq:model}
 s=\frac{2}{\sqrt{k}}\sin\frac{\sqrt{k}\rho}{2},\qquad
 |\nabla s|=\cos\frac{\sqrt{k}\rho}{2},\qquad Q=|\nabla s|^2+\frac{k}{4}s^2=1.
\end{equation}
For $0<\rho<\pi/\sqrt{k}$, the polar metric is
$g=d\rho^2+k^{-1}\sin^2(\sqrt{k}\rho)g_{\mathbb S^{n-1}}$, where
$d\rho^2=d\rho\otimes d\rho$. On the distance spheres,
$\nabla^2\rho$ is half the $\rho$-derivative of the tangential
metric. Its radial components vanish since $|\nabla\rho|=1$.
Hence
\[
 \nabla^2\rho=\sqrt{k}\cot(\sqrt{k}\rho)(g-d\rho^2).
\]
Since $s^2/2=(1-\cos(\sqrt{k}\rho))/k$, its Hessian is
\begin{align*}
 \tfrac12\nabla^2s^2
 &=\cos(\sqrt{k}\rho)\,d\rho^2
       +\frac{\sin(\sqrt{k}\rho)}{\sqrt{k}}\nabla^2\rho\\
 &=\cos(\sqrt{k}\rho)g
   =\left(1-\frac{ks^2}{2}\right)g .
\end{align*}
By $Q=1$, the coefficient $1-ks^2/2$ equals
$|\nabla s|^2-ks^2/4$. Thus $T=0$ and $B_{p,k}=0$ on the
sphere. Taking the $\A$-trace of the Hessian identity and
subtracting $\tr_\A(ds\otimes ds)$ gives
\[
 \tr_\A\nabla^2s=(n-1)\frac{|\nabla s|^2}{s}
                     -\frac{(n+p-2)ks}{4}.
\]
Consequently,
\begin{align*}
 \tr_\A\nabla^2(s^{-a})
 &=-as^{-a-1}\tr_\A\nabla^2s
      +a(a+1)(p-1)s^{-a-2}|\nabla s|^2\\
 &=\frac{a(n+p-2)k}{4}s^{-a}=\Lambda G .
\end{align*}
At the antipode $s^2$ and $G$ are smooth, $\nabla s=0$ and
$\tfrac12\nabla^2s^2=-g$. Hence
$\nabla^2G=a s^{-a-2}g=(ak/4)Gg$ there, which satisfies the normalized
equation in every unit direction. The model has $\rho^aG\to1$ at the pole.

\paragraph{The conformal $p$-Laplacian}

Let $R_g$ be the scalar curvature. The Schouten tensor $P_g$ and
the intermediate Schouten tensor $P_g^{(p)}$ of Liu--Ma--Qing--Zhong
\cite{LMQZ} are
\begin{align*}
 P_g&=\frac{1}{n-2}\left(\Ric-\frac{R_g}{2(n-1)}g\right),\\
 P_g^{(p)}&=(p-2)P_g+(\tr_g P_g)g
   =\frac{p-2}{n-2}\Ric+\frac{n-p}{2(n-1)(n-2)}R_g g .
\end{align*}
For a positive function $u$, work where $\nabla u\ne0$ and define
$\nu_u=\nabla u/|\nabla u|$ and
$\A_u^{ij}=g^{ij}+(p-2)\nu_u^i\nu_u^j$. The trace in the metric
$\A_u^{-1}$ is
\[
 \tr_{\A_u}S=\tr_g S+(p-2)S(\nu_u,\nu_u).
\]
In particular,
\[
 \tr_{\A_u}\nabla^2u=|\nabla u|^{2-p}\Delta_pu,\qquad
 \tr_{\A_u}P_g=P_g^{(p)}(\nu_u,\nu_u).
\]
We define the conformal $p$-Laplacian by
\[
 L_pu:=-\Delta_pu+\frac{a}{2}u|\nabla u|^{p-2}\tr_{\A_u}P_g .
\]
For $\bar g=u^{4/a}g=e^{2\varphi}g$, where $\varphi=(2/a)\log u$,
the conformal change of the Schouten tensor is
\[
 P_{\bar g}-P_g=-\nabla^2\varphi+d\varphi\otimes d\varphi
                         -\tfrac12|\nabla\varphi|^2g .
\]
Since $\nabla\varphi$ is parallel to $\nu_u$, taking the
$\A_u$-trace gives
\begin{align*}
 \tr_{\A_u}(P_{\bar g}-P_g)
 &=-\tr_{\A_u}\nabla^2\varphi-\frac{n-p}{2}|\nabla\varphi|^2\\
 &=-\frac{2}{au}\tr_{\A_u}\nabla^2u
   +\left(\frac{2(p-1)}{a}-\frac{2(n-p)}{a^2}\right)
                     \frac{|\nabla u|^2}{u^2}\\
 &=-\frac{2}{au}|\nabla u|^{2-p}\Delta_pu .
\end{align*}
The quadratic terms cancel because $a(p-1)=n-p$. Thus
\[
 L_pu=\frac{a}{2}u|\nabla u|^{p-2}\tr_{\A_u}P_{\bar g}.
\]
If $\bar\nu_u=u^{-2/a}\nu_u$ is the corresponding
$\bar g$-unit vector, then
$\tr_{\A_u}P_{\bar g}=u^{4/a}P_{\bar g}^{(p)}(\bar\nu_u,\bar\nu_u)$.
Hence $L_pu=0$ prescribes zero intermediate Schouten curvature in
the gradient direction for $\bar g$.

For $u=G$, we have $\A_G=\A$ and $\bar g=s^{-4}g$. Substituting
$\varphi=-2\log s$ in the Schouten transformation gives
\[
 P_{\bar g}-P_g
 =\frac{2}{s}\nabla^2s+\frac{2}{s^2}
      \bigl(ds\otimes ds-|\nabla s|^2g\bigr)
 =\frac{2}{s^2}\left(\tfrac12\nabla^2s^2-|\nabla s|^2g\right).
\]
By the definition of $T$ in \eqref{eq:T}, this is equivalent to
\begin{equation}\label{eq:schouten}
 T=\frac{s^2}{2}\left(P_{\bar g}-P_g+\frac{k}{2}g\right).
\end{equation}
On the round sphere, $\Ric=(n-1)kg$ gives $P_g=\tfrac{k}{2}g$.
For the model \eqref{eq:model}, we have $T=0$, so $P_{\bar g}=0$
and the conformally flat metric $\bar g$ is flat. Since
$\tr_{\A}g=n+p-2$, the coefficient in $L_p$ is
\[
 \frac{a}{2}\tr_{\A}P_g
   =\frac{a}{2}\frac{(n+p-2)k}{2}
   =\frac{(n-p)(n+p-2)k}{4(p-1)}=\Lambda .
\]
Thus $L_pG=0$ on the spherical model gives
\eqref{eq:G-intro}. On a manifold satisfying \eqref{eq:ric},
\eqref{eq:G-intro} uses the same constant $\Lambda$.
For $2\leq p<n$, both $\Ric$ and $R_g g$ have nonnegative
coefficients in $P_g^{(p)}$, so
$P_g^{(p)}\geq \tfrac{(n+p-2)k}{2}g$.

Equation \eqref{eq:schouten} identifies $2T/s^2$ as the change
$P_{\bar g}-P_g$ minus its spherical value $-\tfrac{k}{2}g$.
For a solution of \eqref{eq:G-intro}, the traced conformal
change gives
\[
 \tr_{\A}(P_{\bar g}-P_g)
 =-\frac{2}{aG}|\nabla G|^{2-p}\Delta_pG
 =-\frac{2\Lambda}{a}=-\frac{k}{2}\tr_{\A}g .
\]
Thus \eqref{eq:G-intro} is equivalent on the regular set to
$\tr_{\A}T=0$.

When $p=2$, the $\A$-trace is the $g$-trace and $T$ is the usual
trace-free part of $\tfrac12\nabla^2s^2$. Using
$a=n-2$ and $\tr_gP_g=R_g/(2(n-1))$, we recover the classical
conformal Laplacian
\[
 L_2u=-\Delta u+\frac{n-2}{4(n-1)}R_g u .
\]
The spherical value $R_g=n(n-1)k$ gives the linear comparison
operator $-\Delta+\tfrac{n(n-2)k}{4}$ studied by Manea \cite{Manea}.

\paragraph{The linearized Bochner formulas.}
Define
\[
 L_v\phi:=\diver\bigl(|\nabla v|^{p-2}\A\nabla\phi\bigr).
\]
Since $\A\nabla v=(p-1)\nabla v$, we have
\begin{equation}\label{eq:Lv-v}
 L_vv=(p-1)\Delta_pv.
\end{equation}
Differentiating the flux and commuting covariant derivatives
gives
\[
 (\Delta_pv)_{;\ell}
 =\nabla_i\bigl(|\nabla v|^{p-2}\A^{ij}v_{;j\ell}\bigr)
   -|\nabla v|^{p-2}\Ric_{\ell j}v_{;j}.
\]
Contract with $v_{;\ell}$ and apply the product rule to obtain
\begin{align}\label{eq:pBochner}
 \frac12L_v(|\nabla v|^2)
 ={}&|\nabla v|^{p-2}
       \left[|\nabla^2v|_{\A,g}^2+\Ric(\nabla v,\nabla v)\right]
       +\langle\nabla v,\nabla\Delta_pv\rangle.
\end{align}
Apply the chain rule to $(|\nabla v|^2)^{p/2}$ and use
$d|\nabla v|=\nabla^2v(\nu,\cdot)$. The extra square combines
with $|\nabla^2v|_{\A,g}^2$ to give the $p$-Bochner formula
\cite{KN,Wang,WC}.
\begin{align}\label{eq:p-power-Bochner}
 \frac1pL_v(|\nabla v|^p)
 ={}&|\nabla v|^{2p-4}
       \left[|\nabla^2v|_{\A,\A}^2+\Ric(\nabla v,\nabla v)\right]
       +|\nabla v|^{p-2}\langle\nabla v,\nabla\Delta_pv\rangle.
\end{align}

\begin{lemma}[The radius divergence identity]\label{prop:bochner}
On $\{|\nabla s|>0\}$, set $F=Q^{p/2}$. Then
\begin{align*}
 \diver\bigl(s^{2-n-a}|\nabla s|^{p-2}\A\nabla F\bigr)
 ={}&(p-1)q^{3-2p}s^{-n-a}\mathcal D_{p,k}\\
 &-\frac{p(p-2)(n+p-2)k}{4}
          s^{2-n-a}|\nabla s|^{p-2}Q^{p/2-1}T(\nu,\nu).
\end{align*}
Setting $k=0$ and identifying $s=b$ gives
$F=|\nabla b|^p$ and $\mathcal D_{p,0}=\mathcal D_p$, so this
recovers \cite[Theorem~1.2, \mbox{(1.11)}]{Wang}.
\end{lemma}

\begin{proof}
Direct differentiation of $Q$ and the definition of $T$ give
\[
 T(\nu,\cdot)=s\nabla^2s(\nu,\cdot)+\frac{ks^2}{4}\nu^\flat,
 \qquad
 dQ=2|\nabla s|\nabla^2s(\nu,\cdot)+\frac{ks}{2}\,ds.
\]
Consequently,
\begin{equation}\label{eq:gradQ}
 dQ=\frac{2|\nabla s|}{s}T(\nu,\cdot),\qquad
 \langle s\nabla s,\nabla Q\rangle=2|\nabla s|^2T(\nu,\nu).
\end{equation}
We next expand the Bochner formula \eqref{eq:pBochner} for $v=s^q$,
keeping the curvature terms.
The tensor decomposition \eqref{eq:Hess-v-T} and
$\tr_{\A}T=0$ imply
\begin{align*}
 \langle T,\A^{-1}\rangle_{\A,g}&=\tr_gT=-(p-2)T(\nu,\nu),\\
 |\A^{-1}|_{\A,g}^2&=n-1+\frac1{p-1},\qquad
 \langle\A^{-1},g\rangle_{\A,g}=n.
\end{align*}
Squaring \eqref{eq:Hess-v-T} therefore gives
\begin{align}\label{eq:Hess-expand}
 \frac{|\nabla^2v|_{\A,g}^2}{q^2s^{2q-4}}
 ={}&|T|_{\A,g}^2-2(p-2)|\nabla s|^2T(\nu,\nu)\notag\\
 &+\left(n-1+\frac1{p-1}\right)|\nabla s|^4
       -\frac{nk s^2}{2}|\nabla s|^2
       +\frac{(n+p-2)k^2s^4}{16}.
\end{align}
To differentiate $\Delta_pv$, first note that
\begin{align*}
 \langle\nabla v,\nabla|\nabla s|^2\rangle
 &=2q s^{q-2}|\nabla s|^2
                           \left(T(\nu,\nu)-\frac{ks^2}{4}\right),\\
 \left\langle\nabla v,\nabla\frac{ks^2}{4}\right\rangle
 &=\frac{qk}{2}s^q|\nabla s|^2.
\end{align*}
Differentiating \eqref{eq:v-relations} now yields
\begin{align}\label{eq:Bochner-gradient}
 &\frac{\langle\nabla v,\nabla\Delta_pv\rangle}
          {|\nabla v|^{p-2}q^2s^{2q-4}}\notag\\
 &\quad=\left[np|\nabla s|^2
                   -\frac{(p-2)(n+p-2)ks^2}{4}\right]
                       \left(T(\nu,\nu)-\frac{ks^2}{4}\right)
           -\frac{(n+p-2)ks^2}{2}|\nabla s|^2.
\end{align}
For example, differentiating the factor $|\nabla s|^{p-2}$
contributes $p-2$ to the coefficient $2n+n(p-2)=np$;
differentiating $ks^2/4$ gives the last term. These terms record
the derivative of the gradient-dependent potential.

For the left side of \eqref{eq:pBochner}, the second relation in
\eqref{eq:v-relations2} can equivalently be written
\begin{equation}\label{eq:quadratic-in-v}
 |\nabla v|^2=q^2v^{2/p}Q-\frac{q^2k}{4}v^2.
\end{equation}
The product and composition rules are
\begin{align*}
 L_v(fh)&=fL_vh+hL_vf
                  +2|\nabla v|^{p-2}\langle\A\nabla f,\nabla h\rangle,\\
 L_v(v^\gamma)&=\gamma v^{\gamma-1}(p-1)\Delta_pv
       +\gamma(\gamma-1)v^{\gamma-2}(p-1)|\nabla v|^p.
\end{align*}
Apply these with $\gamma=2/p$ and $\gamma=2$ to
\eqref{eq:quadratic-in-v}. Using \eqref{eq:gradQ}, the result is
\begin{align}\label{eq:Bochner-left}
 \frac{L_v(|\nabla v|^2)}{2|\nabla v|^{p-2}q^2s^{2q-4}}
 ={}&\frac{s^2}{2}\frac{L_vQ}{|\nabla v|^{p-2}}
       +Q\left[(n+q-2)|\nabla s|^2
                              -\frac{(n+p-2)ks^2}{4}\right]\notag\\
 &+4|\nabla s|^2T(\nu,\nu)
       -\frac{pks^2}{4}
                 \left[(n+q)|\nabla s|^2
                              -\frac{(n+p-2)ks^2}{4}\right].
\end{align}
More explicitly, the terms obtained by differentiating
$v^{2/p}$ contribute $Q[n|\nabla s|^2-(n+p-2)ks^2/4]$
and $(q-2)Q|\nabla s|^2$; their sum is the second term above.
The product cross term is $4|\nabla s|^2T(\nu,\nu)$, and
$-q^2kv^2/4$ gives the last term.

Substitute \eqref{eq:Hess-expand} and \eqref{eq:Bochner-gradient}
into the right side of \eqref{eq:pBochner}, and compare with
\eqref{eq:Bochner-left}. The coefficients of $|\nabla s|^4$
and $k^2s^4/16$ cancel because
\[
 n-1+\frac1{p-1}=n+q-2,
 \qquad 1+(p-2)=p-1.
\]
In units of $(ks^2/4)|\nabla s|^2$, the remaining scalar coefficient is
\[
 -n(p+2)-2(n+p-2)
       -\bigl[n+q-2-(n+p-2)-p(n+q)\bigr]=-4(n-1).
\]
The coefficient of $|\nabla s|^2T(\nu,\nu)$ is
$np-2(p-2)-4=p(n-2)$. It follows that
\begin{align}\label{eq:before-weight}
 \frac{s^2}{2}\frac{L_vQ}{|\nabla v|^{p-2}}
 ={}&|T|_{\A,g}^2+s^2(\Ric-(n-1)kg)(\nabla s,\nabla s)\notag\\
 &+\left[p(n-2)|\nabla s|^2
                   -\frac{(p-2)(n+p-2)ks^2}{4}\right]T(\nu,\nu).
\end{align}
We now put \eqref{eq:before-weight} into radius divergence form
using the product rule in the proof of
\cite[Theorem~1.2, \mbox{(1.11)}]{Wang}. Since
$|\nabla v|^{p-2}=q^{p-2}s^{2-q}|\nabla s|^{p-2}$ and
$n+a=q(n-1)$, the coefficient satisfies
\[
 s^{2-n-a}|\nabla s|^{p-2}=q^{2-p}v^{2-n}|\nabla v|^{p-2}.
\]
Applying the product rule to $v^{2-n}$ and using
$\A\nabla v=(p-1)\nabla v$ gives, for a smooth function $f$,
\begin{align*}
 &\diver\bigl(s^{2-n-a}|\nabla s|^{p-2}\A\nabla f\bigr)\\
 &\qquad=q^{2-p}v^{1-n}
  \left[vL_v f+(p-1)(2-n)|\nabla v|^{p-2}
                                      \langle\nabla v,\nabla f\rangle\right].
\end{align*}
Divide the last display by $2s^{-n-a}|\nabla s|^{p-2}$. For
$f=Q$, the first term on the right is then the left side of
\eqref{eq:before-weight}. By \eqref{eq:gradQ}, the term from
differentiating $v^{2-n}$ becomes
\[
 \frac{(p-1)(2-n)s^2}{2v}\langle\nabla v,\nabla Q\rangle
 =p(2-n)|\nabla s|^2 T(\nu,\nu).
\]
This cancels the term $p(n-2)|\nabla s|^2T(\nu,\nu)$ in
\eqref{eq:before-weight}. Multiplying back by
$2s^{-n-a}|\nabla s|^{p-2}$ yields the auxiliary identity
\begin{align}\label{eq:base}
 \diver\bigl(s^{2-n-a}|\nabla s|^{p-2}\A\nabla Q\bigr)
 ={}&2s^{-n-a}|\nabla s|^{p-2}
     \bigl[|T|_{\A,g}^2+s^2(\Ric-(n-1)kg)(\nabla s,\nabla s)\bigr]
       \notag\\
 &-\frac{(p-2)(n+p-2)k}{2}
          s^{2-n-a}|\nabla s|^{p-2}T(\nu,\nu).
\end{align}

For $F=Q^{p/2}$, the scalar chain rule gives
\begin{align*}
 \diver\bigl(s^{2-n-a}|\nabla s|^{p-2}\A\nabla F\bigr)
 ={}&\frac p2Q^{p/2-1}
                \diver\bigl(s^{2-n-a}|\nabla s|^{p-2}\A\nabla Q\bigr)\\
 &+\frac{p(p-2)}4s^{2-n-a}|\nabla s|^{p-2}Q^{p/2-2}
                                                     |\nabla Q|_{\A}^2.
\end{align*}
Equation \eqref{eq:gradQ} gives
$|\nabla Q|_{\A}^2=4s^{-2}|\nabla s|^2|T(\nu,\cdot)|_{\A}^2$.
After factoring out $p s^{-n-a}|\nabla s|^{p-2}Q^{p/2-1}$, the
two Hessian squares combine as
\begin{align*}
 |T|_{\A,g}^2+(p-2)\frac{|\nabla s|^2}{Q}|T(\nu,\cdot)|_{\A}^2
 =\frac{|\nabla s|^2}{Q}|T|_{\A,\A}^2
                         +\frac{ks^2}{4Q}|T|_{\A,g}^2.
\end{align*}
Here we used
$|T|_{\A,\A}^2=|T|_{\A,g}^2+(p-2)|T(\nu,\cdot)|_{\A}^2$.
Adding the Ricci term gives $\Hh$ in \eqref{eq:H}. By
\eqref{eq:defect} and $p q^{2-2p}=(p-1)q^{3-2p}$, these terms
give $(p-1)q^{3-2p}s^{-n-a}\mathcal D_{p,k}$. The last term of
\eqref{eq:base} is multiplied by $(p/2)Q^{p/2-1}$, which gives
the radial term in \eqref{eq:master-p}.
\end{proof}

\begin{proof}[\bf Proof of Theorem~\ref{thm:intro-identities}]
Lemma~\ref{prop:bochner} proves \eqref{eq:master-p}. To obtain
the product identity, we use the linearization at $G$, as in
\cite[Theorem~1.2]{Wang}. The gradient coefficients satisfy
\begin{equation}\label{eq:operator-ratio}
 \frac{|\nabla G|^{p-2}}{|\nabla v|^{p-2}}
 =\left(\frac aq\right)^{p-2}s^{-n(p-2)/(p-1)},
 \qquad G=v^{-a/q}.
\end{equation}
Multiplication by $G^2$ gives
$G^2|\nabla G|^{p-2}/|\nabla v|^{p-2}=(a/q)^{p-2}v^{2-n}$,
which is the same radial factor as in the proof of
Lemma~\ref{prop:bochner}. The full operator
\eqref{eq:full-linearization} also differentiates the potential.
Homogeneity of
$u\mapsto\Delta_pu-\Lambda u|\nabla u|^{p-2}$ yields
$\mathscr L_GG=0$; explicitly, the zeroth-order coefficients in
$\mathscr L_G(Gf)$ add to
$(p-1)\Lambda-\Lambda-(p-2)\Lambda=0$.
The remaining product terms are
\begin{align*}
 \mathscr L_G(Gf)
 ={}&G\diver(|\nabla G|^{p-2}\A\nabla f)
       +2|\nabla G|^{p-2}\langle\A\nabla G,\nabla f\rangle\\
 &-\Lambda(p-2)G^2|\nabla G|^{p-4}
                                  \langle\nabla G,\nabla f\rangle.
\end{align*}
The first line is
$G^{-1}\diver(G^2|\nabla G|^{p-2}\A\nabla f)$.
Using \eqref{eq:G-flux} and \eqref{eq:weight} in the last line gives
\begin{equation}\label{eq:groundstate}
 \frac{\mathscr L_G(Gf)}{G|\nabla G|^{p-2}}
 =\frac{\diver\bigl(s^{2-n-a}|\nabla s|^{p-2}\A\nabla f\bigr)}
        {s^{2-n-a}|\nabla s|^{p-2}}
   +\frac{(p-2)(n+p-2)ks}{4|\nabla s|^2}
                                  \langle\nabla s,\nabla f\rangle.
\end{equation}
For $f=Q^{p/2}$, \eqref{eq:gradQ} gives
\[
 s\langle\nabla s,\nabla Q^{p/2}\rangle
       =p|\nabla s|^2Q^{p/2-1}T(\nu,\nu).
\]
The last term in \eqref{eq:groundstate} therefore cancels the
signed term in \eqref{eq:master-p}, proving
\eqref{eq:positive-operator}. Finally,
\[
 G|\nabla G|^{p-2}=a^{p-2}s^{2-n}|\nabla s|^{p-2},
 \qquad p q^{2-2p}=(p-1)q^{3-2p},
\]
which gives \eqref{eq:B-product} with exactly the flat coefficient.
The conjugated operator in \eqref{eq:groundstate} annihilates
constants and has positive definite principal matrix $\A$.
Section~\ref{sec:critical} uses it for the sharp gradient estimate
and then proves the distributional extension of
\eqref{eq:master-p}.
\end{proof}

\section{Sharp spherical comparison}\label{sec:critical}

The radius comparison bounds $Q$ at critical points of $s$.
On the regular set the product identity makes $Q^{p/2}$ a
subsolution of a linear elliptic equation. This allows us to
apply the strong maximum principle.

\subsection{The radius and gradient bounds}

\begin{proof}[\bf Proof of Theorem~\ref{thm:intro-gradient}]
Myers' theorem gives $\diam M\leq\pi/\sqrt{k}$. In the equality
case, Cheng's theorem \cite{Cheng} identifies $M$ with the round
sphere of curvature $k$. Uniqueness in
Proposition~\ref{prop:construction} then identifies $G$ with the
model of \eqref{eq:model}, on which both bounds are equalities.
We now assume $\diam M<\pi/\sqrt{k}$.

\smallskip
\noindent\textbf{Comparison with the spherical kernel.}
Put $\rho=d(o,\cdot)$ and
\[
 f(t)=\left(\frac{2}{\sqrt{k}}\sin\frac{\sqrt{k}t}{2}\right)^{-a},
 \qquad 0<t<\frac{\pi}{\sqrt{k}} .
\]
The spherical equation in Section~\ref{sec:conformal} reads
\[
 (p-1)f''+(n-1)\sqrt{k}\cot(\sqrt{k}t)f'=\Lambda f .
\]
Also $f'/f=-(a\sqrt{k}/2)\cot(\sqrt{k}t/2)<0$. At a smooth
point of $\rho$, the gradient of $f(\rho)$ is parallel to
$\nabla\rho$, and the normalized second-order expression for
$f(\rho)$ is
\[
 (p-1)f''(\rho)+f'(\rho)\Delta\rho
 \geq (p-1)f''(\rho)+(n-1)\sqrt{k}\cot(\sqrt{k}\rho) f'(\rho)
 =\Lambda f(\rho).
\]
Laplacian comparison gives the inequality because $f'<0$.
With the sign in \eqref{eq:normalized}, $f(\rho)$ is a subsolution.

At a cut point $x$, choose a minimizing segment from $o$ to
$x$. Let $o_\eta$ lie on it at distance $\eta$ from $o$.
Along the reversed segment, $o_\eta$ is strictly before the
cut time from $x$, since the segment minimizes all the way
to $o$. By symmetry of the cut relation, $d(o_\eta,\cdot)$
is smooth near $x$. The triangle inequality gives
$\rho_\eta=\eta+d(o_\eta,\cdot)\geq\rho$, with equality at
$x$. Since $f$ is decreasing, any smooth upper test for
$f(\rho)$ at $x$ also touches $f(\rho_\eta)$ from above.
Its gradient equals the nonzero gradient of $f(\rho_\eta)$
and its Hessian is no smaller. Ellipticity and Laplacian
comparison at $o_\eta$ bound the second-order expression
for the test from below by
\[
 (p-1)f''(t)+(n-1)\sqrt{k}\cot(\sqrt{k}(t-\eta))f'(t),
 \qquad t=\rho(x).
\]
This tends to $\Lambda f(t)$ as $\eta\downarrow0$. Hence the
subsolution inequality holds at cut points as well.

Both $G$ and $f(\rho)$ have leading term $\rho^{-a}$. For each
$0<\delta<1$, we therefore have $(1-\delta)f(\rho)\leq G$
on a sufficiently small sphere about $o$. The normalized
equation is homogeneous under positive multiplication, so
comparison on the complement of that ball gives the same
inequality there. Shrinking the ball and letting
$\delta\downarrow0$ yields $G\geq f(\rho)$, or
$s\leq 2k^{-1/2}\sin(\sqrt{k}\rho/2)$.

\smallskip
\noindent\textbf{The maximum of $Q$.}
By \eqref{eq:pole}, $Q$ extends continuously to $o$ with $Q(o)=1$.
At any critical point away from $o$, the radius bound gives
\[
 Q=\frac{ks^2}{4}\leq
 \sin^2\!\left(\frac{\sqrt{k}\diam M}{2}\right)<1.
\]
There is at least one such point, since $s(o)=0$ and $s>0$ away
from $o$, so a maximum of $s$ lies in the punctured manifold.

On the regular set, put $F=Q^{p/2}$. Identity
\eqref{eq:positive-operator} gives
\[
 \frac{\mathscr L_G(GF)}{G|\nabla G|^{p-2}}
   =\frac{p}{s^2}Q^{p/2-1}\Hh\geq0 .
\]
By \eqref{eq:groundstate}, the operator on the left has principal
part $\tr_{\A}\nabla^2 F$, smooth first-order coefficients and
zero zeroth-order term. Thus the strong maximum principle
applies in a neighborhood of each regular point.
If $Q(x)\geq1$ at some $x\ne o$, continuity and compactness
give a global maximum attained away from $o$. Its value is
at least $1$, so all maximizers away from $o$ are regular.
Their set is closed in $M\setminus\{o\}$ and open there by
the strong maximum principle for $F$. Since the punctured
manifold is connected, this set would contain every point
away from $o$, including a maximum point of $s$. At such
a point the strict critical-point bound gives $Q<1$, a
contradiction. Thus $Q<1$ away from $o$ when
$\diam M<\pi/\sqrt{k}$, which proves the rigidity statement.
Finally, since $s=G^{-1/a}$,
\[
 Q=\frac{|\nabla G|^2+(a^2k/4)G^2}{a^2G^{2+2/a}} ,
\]
which gives \eqref{eq:intro-G-gradient}.
\end{proof}

\subsection{Weighted estimates at critical points}

We first bound the weighted Hessian of $s$. This bound
allows us to pass through the critical set in the divergence
identities. A further logarithmic estimate is used in the
first-order expression for the correction.

\begin{lemma}\label{lem:weights}
For every compact $K\Subset M\setminus\{o\}$,
\begin{equation}\label{eq:weights}
 \int_{K\cap\{|\nabla s|>0\}}|\nabla s|^{p-2}
       \left(1+\bigl|\log|\nabla s|\bigr|^2+|\nabla^2s|^2\right)\dd<\infty.
\end{equation}
For $1<p\leq2$ the critical set has volume zero. For $p>2$ we
extend the weighted densities by zero on this set.
\end{lemma}

\begin{proof}
Write $u=G_\varepsilon$, $t=\varepsilon^2+|\nabla u|^2$ and
$\A_\varepsilon=I+(p-2)\nabla u\otimes\nabla u/t$.
On a slightly larger compact neighborhood of $K$, the
$C^1$ convergence and positivity in
Proposition~\ref{prop:construction} give $c\leq u\leq C$
and $t\leq C$ for small $\varepsilon$. The eigenvalues of
$\A_\varepsilon$ lie in $[\lambda,\max\{1,p-1\}]$, where
$\lambda=\min\{1,p-1\}$.

\smallskip
\noindent\textbf{The weight.}
Choose a smooth cutoff $\eta$ supported in the larger
neighborhood and equal to $1$ on $K$. Test
\eqref{eq:regularized} with $\eta^2h(t)/u$, where $h$ is smooth
on $(0,\infty)$. Integration by parts gives
\begin{align}\label{eq:test-reciprocal}
 \Lambda\int\eta^2t^{(p-2)/2}h(t)\dd
 &=\int t^{(p-2)/2}h(t)
   \left(\frac{\eta^2|\nabla u|^2}{u^2}
         -\frac{2\eta}{u}\langle\nabla u,\nabla\eta\rangle\right)\dd
   \notag\\
 &\quad-\int\frac{\eta^2}{u}t^{(p-2)/2}h'(t)
                            \langle\nabla u,\nabla t\rangle\dd .
\end{align}
For $h=1$, the last integral is zero. The others are bounded
using $|\nabla u|\leq t^{1/2}$, since the resulting powers of
$t$ are $p/2$ and $(p-1)/2$. Since $\Lambda>0$, this gives a
uniform local bound for $\int t^{(p-2)/2}\dd$.

\smallskip
\noindent\textbf{The Hessian.}
The calculation of \eqref{eq:pBochner} for the regularized
flux gives
\begin{align}\label{eq:epsilon-bochner}
 \frac12\diver\bigl(t^{(p-2)/2}\A_\varepsilon\nabla t\bigr)
 =t^{(p-2)/2}\bigg[&
      |\nabla^2u|_{\A_\varepsilon,g}^2+\Ric(\nabla u,\nabla u)
      +\Lambda|\nabla u|^2\notag\\
 &+\Lambda(p-2)u
             \frac{\nabla^2u(\nabla u,\nabla u)}{t}\bigg].
\end{align}
The last two terms come from differentiating
$\Lambda u t^{(p-2)/2}$. The Hessian square is at least
$\lambda|\nabla^2u|^2$. Multiply by $\eta^2$ and integrate.
Using $\nabla t=2\nabla^2u(\nabla u,\cdot)$, the cutoff term
is bounded by $C\int t^{(p-2)/2}\eta|\nabla\eta|\sqrt{t}|\nabla^2u|\dd$.
The last term on the right of \eqref{eq:epsilon-bochner} is
bounded in the integral by $C\int\eta^2t^{(p-2)/2}|\nabla^2u|\dd$.
Apply Young's inequality to both terms, with the coefficients
of the weighted Hessian squares chosen to absorb them into
the left side. This gives
\begin{equation}\label{eq:Hess-bound}
 \int\eta^2t^{(p-2)/2}|\nabla^2u|^2\dd
 \leq C\int\bigl(t^{p/2}|\nabla\eta|^2+\eta^2t^{(p-2)/2}\bigr)\dd
 \leq C .
\end{equation}
Here the Ricci and $\Lambda|\nabla u|^2$ terms have nonnegative
sign, and the last bound uses the weight estimate.

\smallskip
\noindent\textbf{The logarithm.}
Use $h(t)=\log^2(t/B)$ in \eqref{eq:test-reciprocal}, with $B$
larger than the uniform bound for $t$. The integrals containing
$h$ on the right are bounded since $t^{p/2}h$ and
$t^{(p-1)/2}h$ are bounded on $(0,B]$. Also
$|\langle\nabla u,\nabla t\rangle|/t\leq2|\nabla^2u|$.
The term containing $h'$ is therefore bounded by
\begin{equation}\label{eq:log-test}
 \frac{\Lambda}{2}\int\eta^2t^{(p-2)/2}h(t)\dd
       +C\int\eta^2t^{(p-2)/2}|\nabla^2u|^2\dd .
\end{equation}
Use \eqref{eq:Hess-bound} and absorb the first term to bound
the integral of $\eta^2t^{(p-2)/2}\log^2(t/B)$ uniformly.

By local $C^2$ convergence on the regular set and Fatou's
lemma, the three bounds pass to $G$ there. The chain rule
for $s=G^{-1/a}$ gives $|\nabla s|\asymp|\nabla G|$ and
$|\nabla^2s|\leq C(1+|\nabla^2G|)$ on $K$. This proves
\eqref{eq:weights}. On the critical set $t\to0$ by $C^1$
convergence. For $p<2$ the weight $t^{(p-2)/2}$ diverges
there, and for $p=2$ the logarithmic factor diverges. Fatou's
lemma gives the volume-zero assertion in both cases.
\end{proof}

\subsection{Distributional identities and the pole flux}

On compact sets away from $o$, $Q\geq ks^2/4>0$.
By \eqref{eq:gradQ}, the current in the divergence identity
for $Q^{\beta/2}$ satisfies
\begin{equation}\label{eq:current-estimate}
 \bigl|s^{2-n-a}|\nabla s|^{p-2}\A\nabla Q^{\beta/2}\bigr|
 \leq C|\nabla s|^{p-1}(1+|\nabla^2s|),\qquad \beta>0 .
\end{equation}
Applying the chain rule to \eqref{eq:base} and using
\eqref{eq:gradQ} bounds its divergence density on the regular
set by $C|\nabla s|^{p-2}(1+|\nabla^2s|^2)$. Extend the current
and this density by zero on the critical set. Both extensions
are locally integrable by \eqref{eq:weights}.

In testing the divergence identity, insert a cutoff
$\chi_\varepsilon(|\nabla s|)$ which rises from $0$ to $1$
on $\varepsilon<|\nabla s|<2\varepsilon$, with
$|\chi_\varepsilon'|\leq C/\varepsilon$. The cutoff is
smooth because it is identically zero in a neighborhood
of the critical set. Its derivative is supported where
$|\nabla|\nabla s||\leq|\nabla^2s|$ and
$|\nabla s|/\varepsilon\leq2$. Hence the cutoff error is
bounded by
\[
 C\int_{K\cap\{\varepsilon<|\nabla s|<2\varepsilon\}}
             |\nabla s|^{p-2}(1+|\nabla^2s|^2)\dd
       \longrightarrow0 .
\]
The remaining terms converge by dominated convergence.
In particular \eqref{eq:master-p} holds in distributions.
For the radius current $s^{1-n}|\nabla s|^{p-2}\nabla s$ the
same cutoff gives the bound with $|\nabla^2s|$ in place of
$1+|\nabla^2s|^2$, so \eqref{eq:radius-flux} also holds in
distributions off the pole.

For a locally integrable current $X$ whose distributional
divergence is locally integrable, test with
$\int_0^s\zeta(t)\,dt$, where $\zeta\in C_c^\infty((0,\infty))$.
This $C^1$ test is supported away from $o$ and can be
approximated in $C^1$ by smooth tests. Fubini and coarea give
\[
 \int_0^\infty\zeta(r)\int_{s>r}\diver X\dd\,dr
 =-\int_M\zeta(s)\langle X,\nabla s\rangle\dd
 =-\int_0^\infty\zeta(r)\int_{s=r}\langle X,\nu\rangle\da\,dr .
\]
The level integral is over the regular part. Any locally
integrable volume density supported on $\{|\nabla s|>0\}$
gives zero mass to each individual level, since its regular
part is a smooth hypersurface. The tested identity gives,
for almost every $r>0$,
\begin{equation}\label{eq:superlevel-flux}
 \int_{s>r}\diver X\dd=-\int_{s=r}\langle X,\nu\rangle\da.
\end{equation}

Finally, the pole estimates \eqref{eq:app-G-derivatives} give
\[
 G|\nabla G|^{p-2}=a^{p-2}\rho^{2-n}(1+O(\rho^\sigma)),\qquad
 \int_{\rho=\delta}|\nabla G|^{p-2}\partial_\rho G\da
       =-a^{p-1}\omegaN+O(\delta^\sigma).
\]
Both the potential density and the flux field are locally
integrable at $o$. By \eqref{eq:G-flux} and the weak radius
equation, \eqref{eq:G-intro} holds off $o$. Testing it outside
$B_\delta(o)$, where the inner normal is $-\nabla\rho$, and
letting $\delta\downarrow0$ gives
\begin{equation}\label{eq:source-normalization}
 -\Delta_pG+\Lambda G|\nabla G|^{p-2}
     =a^{p-1}\omegaN\,\delta_o
\end{equation}
in distributions.

\section{Three monotonicity formulas}\label{sec:monotonicity}

Following Manea \cite{Manea}, we begin with a general level-set average before
choosing its integrand. This identifies the potential-volume term
independently of the Bochner formula. Write
\begin{equation}\label{eq:I-f}
 I_f(r):=r^{1-n}\int_{s=r}|\nabla s|^{p-1}f\da
       +\frac{(n+p-2)k}{4}\int_{s<r}s^{2-n}|\nabla s|^{p-2}f\dd.
\end{equation}
We will use $f=1$ and $f=Q^{\beta/2}$. These functions and their
weighted currents satisfy the estimates of
Section~\ref{sec:critical}.

\begin{lemma}\label{lem:flux}
For these choices, $I_f$ has a locally absolutely continuous
representative and
\begin{equation}\label{eq:fluxdiff}
 I_f'(r)=r^{1-n}\int_{s=r}|\nabla s|^{p-2}\partial_\nu f\da
\end{equation}
for almost every $r$. Moreover, $I_1\equiv\omegaN$, and
$I_{Q^{\beta/2}}(r)\to\omegaN$ at the pole.
\end{lemma}

\begin{proof}
Let $\Sigma_r=\{s=r\}$ be a regular level and let
$H_\Sigma=\diver_{\Sigma_r}\nu=\diver\nu$. Along a normal
curve $x(r)$ with $s(x(r))=r$, differentiation gives
$\langle\nabla s,x'(r)\rangle=1$. Since $x'(r)$ is parallel to
$\nu$, the velocity is $V=\nu/|\nabla s|=\nabla s/|\nabla s|^2$.
Push a tangent frame forward by this flow, with
$e_1,\ldots,e_{n-1}$ orthonormal at the initial level. The
derivative of the induced metric at that level is
\[
 (g_{\Sigma_r})'_{ij}
 =\langle\nabla_{e_i}V,e_j\rangle+\langle e_i,\nabla_{e_j}V\rangle .
\]
The derivative of the area element is half the trace times the
area element itself, so
\[
 \frac{d}{dr}d\sigma
 =\left(\sum_i\langle\nabla_{e_i}V,e_i\rangle\right)d\sigma
 =\frac{H_\Sigma}{|\nabla s|}\,d\sigma .
\]
In the second equality the derivative of $|\nabla s|^{-1}$ is
multiplied by $\langle\nu,e_i\rangle=0$. For a smooth integrand $j$,
its derivative along this motion is
$\langle\nabla j,V\rangle=\partial_\nu j/|\nabla s|$. Differentiating
the pullback of $j\,d\sigma$ therefore gives
\[
 \frac{d}{dr}\int_{s=r}j\da
 =\int_{s=r}\frac{\partial_\nu j+H_\Sigma j}{|\nabla s|}\da .
\]
Take $j=|\nabla s|^{p-1}f$. The product rule yields
\begin{align*}
 \frac{\partial_\nu j+H_\Sigma j}{|\nabla s|}
 &=|\nabla s|^{p-2}\partial_\nu f
    +\frac{f}{|\nabla s|}
       \bigl((p-1)|\nabla s|^{p-2}\partial_\nu|\nabla s|
                 +|\nabla s|^{p-1}H_\Sigma\bigr)\\
 &=|\nabla s|^{p-2}\partial_\nu f+\frac{f}{|\nabla s|}\Delta_ps .
\end{align*}
The bracket is $\diver(|\nabla s|^{p-1}\nu)=\Delta_ps$. It follows
from \eqref{eq:s-divergence}, with $s=r$ on the level, that
\begin{align*}
 &\frac{d}{dr}\left(r^{1-n}\int_{s=r}|\nabla s|^{p-1}f\da\right)\\
 &\quad=(1-n)r^{-n}\int_{s=r}|\nabla s|^{p-1}f\da
    +r^{1-n}\int_{s=r}
       \left(|\nabla s|^{p-2}\partial_\nu f
                      +\frac{f}{|\nabla s|}\Delta_ps\right)\da\\
 &\quad=r^{1-n}\int_{s=r}|\nabla s|^{p-2}\partial_\nu f\da
    -\frac{(n+p-2)k}{4}r^{2-n}
           \int_{s=r}|\nabla s|^{p-3}f\da .
\end{align*}
Here the term $(n-1)|\nabla s|^p/s$ in $\Delta_ps$ cancels
the derivative of $r^{1-n}$. The derivative of the volume term
in \eqref{eq:I-f} is
\[
 \frac{d}{dr}\left(\frac{(n+p-2)k}{4}
            \int_{s<r}s^{2-n}|\nabla s|^{p-2}f\dd\right)
 =\frac{(n+p-2)k}{4}r^{2-n}\int_{s=r}|\nabla s|^{p-3}f\da ,
\]
by coarea. This cancels the remaining potential term and gives
\eqref{eq:fluxdiff}.

For general levels, take the current
$X=fs^{1-n}|\nabla s|^{p-2}\nabla s$. On the regular set
\begin{equation*}
 \diver X=s^{1-n}|\nabla s|^{p-2}\langle\nabla s,\nabla f\rangle
   -\frac{(n+p-2)k}{4}s^{2-n}|\nabla s|^{p-2}f .
\end{equation*}
Here we used \eqref{eq:radius-flux}. The function $f$ is bounded
locally, and \eqref{eq:gradQ} gives
$|\nabla f|\leq C|\nabla s|(1+|\nabla^2s|)$ away from the pole.
Thus both terms are locally integrable by Lemma~\ref{lem:weights}.
The cutoff error is bounded by the cutoff error for the radius
flux in Section~\ref{sec:critical} times a local bound for $f$.
This proves the identity in distributions with the zero extensions
of the two densities.
The flux of $X$ in direction $\nu$ is
$r^{1-n}\int_{s=r}|\nabla s|^{p-1}f\da$. Apply
\eqref{eq:superlevel-flux} at $r_1$ and $r_2$. The flux at
$r_2$ minus the flux at $r_1$ is
$\int_{r_1<s<r_2}\diver X\dd$, since the zero-extended density
gives zero mass to the end levels. Adding the difference of
the volume terms cancels the potential term. For almost
every pair $0<r_1<r_2$ we obtain
\begin{align*}
 I_f(r_2)-I_f(r_1)
 &=\int_{r_1<s<r_2}s^{1-n}|\nabla s|^{p-2}
                      \langle\nabla s,\nabla f\rangle\dd\\
 &=\int_{r_1}^{r_2}t^{1-n}
          \int_{s=t}|\nabla s|^{p-2}\partial_\nu f\da\,dt .
\end{align*}
In the last step, the factor $|\nabla s|$ in
$\langle\nabla s,\nabla f\rangle$ cancels the coarea denominator.
The right side is the integral of a locally integrable function,
so it gives the locally absolutely continuous representative
and \eqref{eq:fluxdiff}.

Near $o$, \eqref{eq:pole} gives $\partial_\rho s=1+O(\rho^\sigma)$.
For small $r$ the level is a radial graph
$\rho=r(1+O(r^\sigma))$, with angular derivatives of order
$O(r^{1+\sigma})$ by implicit differentiation of $s=r$.
The area is therefore $\omegaN r^{n-1}(1+O(r^\sigma))$.
Since $|\nabla s|=1+O(r^\sigma)$ and $f\to1$, the surface term
in \eqref{eq:I-f} tends to $\omegaN$. The volume term is $O(r^2)$
because its radial integrand is $O(\rho^{2-n}\rho^{n-1})$.
This proves the pole limits, and $I_1\equiv\omegaN$ follows from
\eqref{eq:fluxdiff} with $f=1$.
\end{proof}

In particular $A=I_{Q^{p/2}}$. The gradient estimate gives the
useful uncorrected bound $0\leq A\leq I_1=\omegaN$.
We now compute the correction associated with the last term of
\eqref{eq:master-p}.

\begin{lemma}[The geometric correction]\label{lem:correction}
The integral defining $K$ in \eqref{eq:K-geometric} is absolutely
convergent. It defines a locally absolutely continuous function,
$K(r)\to0$ as $r\downarrow0$, and, for almost every $r>0$,
\begin{equation}\label{eq:Kprime}
 K'(r)=-\frac{p(p-2)(n+p-2)k}{4(p-1)}r^{a-1}
    \int_{s>r}s^{2-n-a}|\nabla s|^{p-2}Q^{p/2-1}T(\nu,\nu)\dd.
\end{equation}
\end{lemma}

\begin{proof}
On compact sets away from $o$, the factors $s$ and $Q$ are bounded
above and below by positive constants. From \eqref{eq:T},
$|T|\leq C(1+|\nabla^2s|)$ there, so Lemma~\ref{lem:weights}
and Cauchy--Schwarz give local integrability of
$s^{2-n-a}|\nabla s|^{p-2}Q^{p/2-1}|T|$.
At the pole, \eqref{eq:pole} and the definitions of $Q,T,\Hh$ give
\begin{equation}\label{eq:pole-defects}
 |\nabla s|=1+O(s^\sigma),\quad Q=1+O(s^\sigma),\quad
 T=O(s^\sigma),\quad \Hh=O(s^{2\sigma}+s^2).
\end{equation}
Indeed, $\tfrac12\nabla^2s^2=g+O(s^\sigma)$ and
$|\nabla s|^2-ks^2/4=1+O(s^\sigma)$, while the curvature term
in $\Hh$ is $O(s^2)$. In \eqref{eq:K-geometric} use
$\min\{r,s\}^a\leq s^a$. The absolute integrand is then
$O(s^{2-n+\sigma})$ near $o$, and multiplication by the radial
volume factor gives $O(s^{1+\sigma})\,ds$. Thus the integral
is absolutely convergent, and dominated convergence gives
$K(r)\to0$ as $r\downarrow0$.

For a fixed $s>0$, $\min\{r,s\}^a=r^a$ for $r<s$ and is
constant for $r>s$. In particular,
\[
 \min\{r_2,s\}^a-\min\{r_1,s\}^a
       =a\int_{r_1}^{r_2} t^{a-1}\mathbf 1_{\{s>t\}}\,dt .
\]
If $r_1>0$, the right side only uses values of $s$ away from
zero. Fubini in \eqref{eq:K-geometric} therefore gives
\[
 K(r_2)-K(r_1)
 =-\frac{p(p-2)(n+p-2)k}{4(p-1)}
   \int_{r_1}^{r_2}t^{a-1}
    \int_{s>t}s^{2-n-a}|\nabla s|^{p-2}Q^{p/2-1}T(\nu,\nu)\dd\,dt .
\]
This proves local absolute continuity and \eqref{eq:Kprime}.
\end{proof}

For the uncorrected volume average $V(r)=r^{-n}\int_0^r t^{n-1}A(t)\,dt$,
coarea and Fubini give its bulk expression. Indeed, writing $f=Q^{p/2}$,
integrating the surface term of $t^{n-1}A(t)$ gives
\[
 \int_0^r\int_{s=t}|\nabla s|^{p-1} f\da\,dt
     =\int_{s<r}|\nabla s|^p f\dd .
\]
For the potential term, the integral in $t$ at a point of $\{s<r\}$
is $\int_s^r t^{n-1}dt=(r^n-s^n)/n$. Hence
\begin{align}\label{eq:raw-volume}
 V(r)
 &=r^{-n}\int_{s<r} f
     \left(|\nabla s|^p-\frac{(n+p-2)k}{4n}s^2|\nabla s|^{p-2}\right)\dd
       \notag\\
 &\quad+\frac{(n+p-2)k}{4n}\int_{s<r}s^{2-n}|\nabla s|^{p-2}f\dd .
\end{align}
In particular
$\widehat V=V+r^{-n}\int_0^r t^{n-1}K(t)\,dt$.
Differentiation of $r^n\widehat V(r)$, using \eqref{eq:corrected}, gives
\begin{equation}\label{eq:AV}
 n\widehat V(r)+r\widehat V'(r)=\widehat A(r).
\end{equation}

\begin{proof}[\bf Proof of Theorem~\ref{thm:intro-monotonicity}]
{\bf The exterior identity.}
Set $f=Q^{p/2}$, so that $A=I_f$. By $\A\nu=(p-1)\nu$ and
Lemma~\ref{lem:flux}, the flux in direction $\nu$ is
\begin{align*}
 \int_{s=r} s^{2-n-a}|\nabla s|^{p-2}\langle\A\nabla f,\nu\rangle\da
 &=(p-1)r^{2-n-a}\int_{s=r}|\nabla s|^{p-2}\partial_\nu f\da\\
 &=(p-1)r^{1-a}A'(r).
\end{align*}
The outward normal of $\{s>r\}$ is $-\nu$. Using
\eqref{eq:superlevel-flux} and \eqref{eq:master-p}, we obtain, for
almost every $r$,
\begin{align*}
 -(p-1)r^{1-a}A'(r)
 &=\int_{s>r}\diver\bigl(s^{2-n-a}|\nabla s|^{p-2}\A\nabla f\bigr)\dd\\
 &=(p-1)q^{3-2p}\int_{s>r}s^{-n-a}\mathcal D_{p,k}\dd\\
 &\quad-\frac{p(p-2)(n+p-2)k}{4}
       \int_{s>r}s^{2-n-a}|\nabla s|^{p-2}Q^{p/2-1}T(\nu,\nu)\dd .
\end{align*}
By \eqref{eq:Kprime}, the last line equals $(p-1)r^{1-a}K'(r)$.
Moving it to the left and dividing by $-(p-1)$ gives
\begin{equation}\label{eq:tail}
 r^{1-a}\widehat A'(r)
 =-q^{3-2p}\int_{s>r}s^{-n-a}\mathcal D_{p,k}\dd .
\end{equation}
{\bf The annular formula.}
The density in \eqref{eq:tail} is locally integrable away from $o$
and zero on the critical set. Coarea gives
\begin{equation}\label{eq:radial-density}
 \int_{r_1<s<r_2}s^{-n-a}\mathcal D_{p,k}\dd
 =\int_{r_1}^{r_2}t^{-n-a}
   \int_{\{s=t\}\cap\{|\nabla s|>0\}}
              \frac{\mathcal D_{p,k}}{|\nabla s|}\da\,dt .
\end{equation}
In particular the integral over a single level is zero for the
volume density, and the tail in \eqref{eq:tail} is locally
absolutely continuous. As $\widehat A$ is locally absolutely
continuous, \eqref{eq:tail} gives a continuous representative of
$\widehat A'$ with one locally integrable weak derivative. Thus
$\widehat A\in W^{2,1}_{\rm loc}\subset C^1$, and \eqref{eq:tail}
holds at each $r$ in the open range of $s$.
Subtracting its values at $r_1$ and $r_2$ gives
\[
 [t^{1-a}\widehat A'(t)]_{r_1}^{r_2}
 =q^{3-2p}\left(\int_{s>r_1}-\int_{s>r_2}\right)
                        s^{-n-a}\mathcal D_{p,k}\dd
 =q^{3-2p}\int_{r_1<s<r_2}s^{-n-a}\mathcal D_{p,k}\dd .
\]
This proves \eqref{eq:intro-M3}. In particular, for almost every $r$ the weak derivative
of the weighted slope is
\begin{equation}\label{eq:slope-density}
 \frac{d}{dr}\bigl(r^{1-a}\widehat A'(r)\bigr)
 =q^{3-2p}r^{-n-a}
    \int_{\{s=r\}\cap\{|\nabla s|>0\}}
               \frac{\mathcal D_{p,k}}{|\nabla s|}\da .
\end{equation}
{\bf The rescaled surface formula.}
Lemmas~\ref{lem:flux} and \ref{lem:correction} give
\begin{equation}\label{eq:normalization}
 \lim_{r\downarrow0}\widehat A(r)=\omegaN,\qquad
 \lim_{r\downarrow0}\widehat V(r)=\frac{\omegaN}{n}.
\end{equation}
The volume limit follows by averaging the surface limit in
\eqref{eq:corrected}. Near the pole the radial integrand of
$s^{-n}\mathcal D_{p,k}$ is $O(s^{2\sigma-1}+s)$ by
\eqref{eq:pole-defects}, which gives integrability at $o$.
Integrate \eqref{eq:tail} using the pole value of $\widehat A$.
The condition $s>t$ in the exterior integral restricts
$0<t<r$ to $0<t<\min\{r,s\}$ at each point. Tonelli gives
\begin{align}\label{eq:kernel}
 \widehat A(r)-\omegaN
 &=-q^{3-2p}\int_Ms^{-n-a}\mathcal D_{p,k}
                   \left(\int_0^{\min\{r,s\}} t^{a-1}\,dt\right)\dd\notag\\
 &=-\frac{q^{3-2p}}{a}\int_M \min\{r,s\}^a s^{-n-a}\mathcal D_{p,k}\dd .
\end{align}
Split the kernel over $\{s<r\}$ and $\{s>r\}$. Subtracting
$a(\widehat A-\omegaN)$ from $r\widehat A'$ now gives
\begin{align*}
 r\widehat A'-a(\widehat A-\omegaN)
 &=-q^{3-2p}r^a\int_{s>r}s^{-n-a}\mathcal D_{p,k}\dd\\
 &\quad+q^{3-2p}
    \left(\int_{s<r}s^{-n}\mathcal D_{p,k}\dd+
           r^a\int_{s>r}s^{-n-a}\mathcal D_{p,k}\dd\right)\\
 &=q^{3-2p}\int_{s<r}s^{-n}\mathcal D_{p,k}\dd .
\end{align*}
The left side multiplied by $r^{-a-1}$ is
$[r^{-a}(\widehat A-\omegaN)]'$, proving \eqref{eq:intro-M2}.\\
{\bf The surface--volume formula.}
For $h>0$ set
$V_h(r)=r^{-h}\int_0^r t^{h-1}\widehat A(t)\,dt$.
Then $rV_h'=\widehat A-hV_h$. Integration by parts gives
\[
 \widehat A-hV_h=r^{-h}\int_0^r t^h\widehat A'(t)\,dt
\]
because $t^h\widehat A(t)\to0$ as $t\downarrow0$. By
\eqref{eq:tail}, the integral on the right is
\begin{align*}
 \int_0^r t^h\widehat A'(t)\,dt
 &=-q^{3-2p}\int_Ms^{-n-a}\mathcal D_{p,k}
                   \left(\int_0^{\min\{r,s\}}t^{h+a-1}\,dt\right)\dd\\
 &=-\frac{q^{3-2p}}{h+a}
    \left(\int_{s<r}s^{h-n}\mathcal D_{p,k}\dd+
          r^{h+a}\int_{s>r}s^{-n-a}\mathcal D_{p,k}\dd\right).
\end{align*}
The near-pole integrability follows from that of
$s^{-n}\mathcal D_{p,k}$ and $h>0$. Combining the last two displays
and dividing by $r$ gives
\begin{align*}
 (h+a)V_h'
 &=-q^{3-2p}r^{-h-1}\int_{s<r}s^{h-n}\mathcal D_{p,k}\dd
    -q^{3-2p}r^{a-1}\int_{s>r}s^{-n-a}\mathcal D_{p,k}\dd\\
 &=\widehat A'-q^{3-2p}r^{-h-1}\int_{s<r}s^{h-n}\mathcal D_{p,k}\dd .
\end{align*}
Therefore
\begin{equation}\label{eq:general-average}
 [\widehat A-(h+a)V_h]'(r)
   =q^{3-2p}r^{-h-1}\int_{s<r}s^{h-n}\mathcal D_{p,k}\dd .
\end{equation}
Taking $h=n$ gives $V_h=\widehat V$ and proves \eqref{eq:intro-M1}.

The signs of the exact formulas follow from $\mathcal D_{p,k}\geq0$.
In particular \eqref{eq:tail} gives $\widehat A'\leq0$.
Then $\int_0^r t^{n-1}\widehat A(t)\,dt\geq (r^n/n)\widehat A(r)$,
so \eqref{eq:AV} gives $\widehat V'\leq0$.
If either sublevel integral vanishes, nonnegativity and
continuity of its integrand on the regular part of the sublevel
give $\Hh=0$ there. The coefficient $ks^2/(4Q)>0$ in
\eqref{eq:H} then gives $T=0$. By \eqref{eq:pole} the sublevel
contains a connected regular punctured neighborhood of $o$.
There $dQ=0$ by \eqref{eq:gradQ}, and the pole limit gives
$Q=1$. Theorem~\ref{thm:intro-gradient} identifies $M$ with
the round sphere. On the model $T=0$, $K=0$,
$\widehat A=\omegaN$, and $\widehat V=\omegaN/n$.
\end{proof}

\begin{proposition}[Total defect]\label{prop:total-defect}
The limit $\widehat A((\max_Ms)^-)$ is finite and satisfies
\begin{equation}\label{eq:total-defect}
 \omegaN-\widehat A((\max_Ms)^-)
       =\frac{q^{3-2p}}a\int_Ms^{-n}\mathcal D_{p,k}\dd.
\end{equation}
The right side vanishes exactly on the round sphere.
\end{proposition}
\begin{proof}
Near $o$, its radial density is $O(s^{2\sigma-1}+s)\,ds$
by \eqref{eq:pole-defects}; away from $o$ it is integrable by
Lemma~\ref{lem:weights}. In \eqref{eq:kernel},
$\min\{r,s\}^as^{-n-a}\leq s^{-n}$ and the kernel tends to
$s^{-n}$ as $r\uparrow\max_Ms$. Dominated convergence proves
\eqref{eq:total-defect} and finiteness of the limit. Zero total
defect implies zero interior defect, so the sharp comparison
rigidity applies. The sphere has zero defect.
\end{proof}

The second formula can also be written with the logarithmic
volume quantity of \cite{Wang}. Fix a reference radius $r_*$ in
the open range of $s$ and define
\begin{equation}\label{eq:log-volume}
 \widehat V_\infty(r):=\int_{r_*}^r
                    \frac{\widehat A(t)-\omegaN}{t}\,dt.
\end{equation}
Then $\widehat V_\infty'=(\widehat A-\omegaN)/r\leq0$, and
\eqref{eq:intro-M2} is equivalently
\begin{equation}\label{eq:log-identity}
 [\widehat A-a\widehat V_\infty]'(r)
 =\frac{q^{3-2p}}r\int_{s<r}s^{-n}\mathcal D_{p,k}\dd\geq0.
\end{equation}
For comparison with Manea's volume integral, define the
quantity before adding the correction by
\begin{align*}
 V_\infty^{\rm raw}(r)
 :=\int_{s>r}s^{-n}|\nabla s|^p(1-Q^{p/2})\dd+\frac{(n+p-2)k}{4}\int_{s<r}s^{2-n}|\nabla s|^{p-2}
                         (Q^{p/2}-1)\log(r/s)\dd.
\end{align*}
Write $f=Q^{p/2}$. By coarea, the derivative of the exterior
integral is $-r^{-n}\int_{s=r}|\nabla s|^{p-1}(1-f)\da$.
For the interior integral, the kernel vanishes at $s=r$ and
$\partial_r\log(r/s)=1/r$. Hence
\begin{align*}
 (V_\infty^{\rm raw})'(r)
 &=\frac1r\left[r^{1-n}\int_{s=r}|\nabla s|^{p-1}(f-1)\da
    +\frac{(n+p-2)k}{4}\int_{s<r}s^{2-n}|\nabla s|^{p-2}(f-1)\dd\right]\\
 &=\frac{I_f(r)-I_1(r)}r=\frac{A(r)-\omegaN}r .
\end{align*}
Thus \eqref{eq:log-volume} equals
$V_\infty^{\rm raw}(r)+\int_{r_*}^rK(t)\,dt/t$ up to an
additive constant. This identifies the logarithmic normalization
without introducing another independent correction.

\paragraph{A first-order expression for the correction.}
The geometric correction also has an expression in terms of $s$
and $\nabla s$. We derive it after the monotonicity argument so
that the auxiliary primitive is introduced only where it is used.

For the exponent $p/2$, define on $\{|\nabla s|>0\}$
\begin{equation}\label{eq:Psi}
 \Psi(s,Q)=\frac{p(p-2)(n+p-2)k}{8}
       \int_1^Q\frac{\tau^{p/2-1}}{\tau-ks^2/4}\,d\tau.
\end{equation}
By \eqref{gradient2}, $ks^2/4<Q\leq1$ on $\{|\nabla s|>0\}$, so the integral is well defined. Its defining derivative is
\begin{equation}\label{eq:PsiQ}
 2|\nabla s|^2\partial_Q\Psi
       =\frac{p(p-2)(n+p-2)k}{4}Q^{p/2-1}.
\end{equation}
This is the coefficient of the radial defect in
\eqref{eq:master-p}. The choice $\Psi(s,1)=0$ fixes the
constant of integration for each $s$ and gives $\Psi=0$ on the
model sphere.

The product rule and \eqref{eq:s-divergence} give
\begin{align*}
 \diver\bigl(s^{3-n-a}|\nabla s|^{p-2}\nabla s\bigr)
 &=s^{3-n-a}\Delta_ps+(3-n-a)s^{2-n-a}|\nabla s|^p\\
 &=s^{2-n-a}|\nabla s|^{p-2}
     \left((2-a)|\nabla s|^2-\frac{(n+p-2)k s^2}{4}\right).
\end{align*}
Moreover, with the partial derivative in $s$ taken at fixed $Q$,
\[
 \langle\nabla\Psi,s\nabla s\rangle
 =s |\nabla s|^2\partial_s\Psi+
       2|\nabla s|^2\partial_Q\Psi\,T(\nu,\nu).
\]
Define the first-order function
\begin{equation}\label{eq:S}
 S=\left((2-a)|\nabla s|^2-\frac{(n+p-2)k s^2}{4}\right)\Psi
                  +s |\nabla s|^2\partial_s\Psi,
\end{equation}
where $\partial_s$ holds $Q$ fixed, then
\begin{align}\label{eq:comp-div}
 \diver\bigl(s^{3-n-a}|\nabla s|^{p-2}\Psi\nabla s\bigr)
 &=s^{2-n-a}|\nabla s|^{p-2}
     \left[S+\frac{p(p-2)(n+p-2)k}{4}Q^{p/2-1}T(\nu,\nu)\right].
\end{align}
Adding \eqref{eq:master-p} cancels the two radial terms and gives
\begin{align}\label{eq:compensated-div}
 &\diver\!\left(s^{2-n-a}|\nabla s|^{p-2}
       \bigl(\A\nabla Q^{p/2}+s\Psi\nabla s\bigr)\right)
       -s^{2-n-a}|\nabla s|^{p-2}S\notag\\
 &\qquad=(p-1)q^{3-2p}s^{-n-a}\mathcal D_{p,k}.
\end{align}

The denominator in \eqref{eq:Psi} leads to a logarithmic
bound near critical points. On compact sets away from the pole,
\begin{equation}\label{eq:psi-bound}
 |\Psi|+|S|\leq C(1+\bigl|\log|\nabla s|\bigr|),
 \qquad \bigl|s|\nabla s|^2\partial_s\Psi\bigr|\leq C.
\end{equation}
To verify these bounds, recall that $Q=|\nabla s|^2+ks^2/4$.
On a compact set away from $o$, $Q$ has a positive lower bound,
so the numerator in the defining integral is bounded. Since
$0<|\nabla s|^2=Q-\frac{ks^2}{4}\leq1-\frac{ks^2}{4}\leq1$,
\[
 |\Psi|\leq C\int_Q^1\frac{d\tau}{\tau-\frac{ks^2}{4}}
       =C\log\frac{1-\frac{ks^2}{4}}{|\nabla s|^2}\leq2C\bigl|\log|\nabla s|\bigr|.
\]
Differentiating at fixed $Q$ gives
\[
 \partial_s\Psi=\frac{p(p-2)(n+p-2)k^2s}{16}
                   \int_1^Q\frac{\tau^{p/2-1}}{(\tau-\frac{ks^2}{4})^2}\,d\tau.
\]
Hence
\[
 \bigl|s|\nabla s|^2\partial_s\Psi\bigr|
       \leq C |\nabla s|^2\int_Q^1\frac{d\tau}{(\tau-\frac{ks^2}{4})^2}
       =C|\nabla s|^2\left(\frac1{|\nabla s|^2}-\frac1{1-\frac{ks^2}{4}}\right)\leq C.
\]
The definition of $S$ now gives the first inequality in
\eqref{eq:psi-bound}.
Lemma~\ref{lem:weights} makes all these densities integrable. The critical-cutoff error for the extra current is bounded by
\[
 C\int_{K\cap\{\varepsilon<|\nabla s|<2\varepsilon\}}
 |\nabla s|^{p-2}(1+\bigl|\log|\nabla s|\bigr|)|\nabla^2s|\dd\longrightarrow0
\]
by Cauchy--Schwarz and absolute continuity of the weighted integrals. Thus \eqref{eq:comp-div} and \eqref{eq:compensated-div} are genuine distributional identities on $M\setminus\{o\}$.

The equivalent first-order expression is
\begin{align}\label{eq:K-first}
 K(r)=\frac{1}{p-1}\bigg[&
 \int_{s<r}s^{2-n}|\nabla s|^{p-2}
                          \left(|\nabla s|^2\Psi+\frac{S}{a}\right)\dd
                       +\frac{r^a}{a}\int_{s>r}
                       s^{2-n-a}|\nabla s|^{p-2}S\dd\bigg].
\end{align}
Here $\Psi$ and $S$ are explicit functions of $s$ and $Q$.
Consequently \eqref{eq:K-first} depends only on the value and the
first derivatives of $G$.

\begin{proof}[\bf Verification of the first-order expression]
On compact sets away from the pole, convergence follows from
Lemma~\ref{lem:weights}, \eqref{eq:psi-bound}, and
Cauchy--Schwarz. At the pole, \eqref{eq:pole-defects} gives
$\Psi,S=O(s^\sigma)$. The interior densities in
\eqref{eq:K-first}, including the volume element, are
$O(s^{1+\sigma})\,ds$. Thus all its integrals converge absolutely.

Integrate \eqref{eq:comp-div} on $M\setminus B_\delta(o)$
against $\min\{r,s\}^a$, first smoothing the kernel in the
$s$ variable. Its gradient tends to $as^{a-1}\nabla s$ on
$\{s<r\}$ and to zero on $\{s>r\}$. The regular part of
$\{s=r\}$ has volume zero and the current is zero at its
critical points. The local bounds above justify removing
the smoothing. At the boundary of $B_\delta(o)$ the
current is smooth, the kernel is $s^a$ for small $\delta$,
and the boundary flux is $O(\delta^{2+\sigma})$. Letting
$\delta\downarrow0$ in the integration by parts gives
\[
 \int_M\min\{r,s\}^a
      \diver\bigl(s^{3-n-a}|\nabla s|^{p-2}\Psi\nabla s\bigr)\dd
 =-a\int_{s<r}s^{2-n}|\nabla s|^p\Psi\dd .
\]
Substituting \eqref{eq:comp-div} and dividing by $-a(p-1)$ gives
\begin{align*}
 &-\frac{p(p-2)(n+p-2)k}{4a(p-1)}
       \int_M\min\{r,s\}^a
                  s^{2-n-a}|\nabla s|^{p-2}Q^{p/2-1}T(\nu,\nu)\dd\\
 &\quad=\frac{1}{a(p-1)}\int_M\min\{r,s\}^a
                  s^{2-n-a}|\nabla s|^{p-2}S\dd
       +\frac{1}{p-1}\int_{s<r}s^{2-n}|\nabla s|^p\Psi\dd .
\end{align*}
The left side is $K(r)$ by its geometric definition. Splitting
the first integral on the right at $s=r$ proves
\eqref{eq:K-first}. This also fixes the normalization of the
primitive: $\Psi(s,1)=0$ makes both first-order densities vanish
on the spherical model.
\end{proof}

\section{The additional exponent and its defect decomposition}
\label{sec:beta}

We now allow the exponent of $Q$ to vary. The chain rule gives
the quadratic form $\Hh_\beta$ and a factor of $\beta$ in the
radial term of the divergence identity.

Recall \eqref{eq:Hbeta} and \eqref{eq:D-beta}. In terms of the
principal tensor $B_{p,k}$, the density is
\begin{align}\label{eq:beta-B-density}
 \mathcal D_{p,k}^{(\beta)}
 =Q^{(\beta-p)/2}\bigg[\mathcal D_{p,k}
       +(\beta-p)\left(\frac{Q}{|\nabla s|^2}\right)^{(p-2)/2}
          \frac{|\nabla s|^2}{Q}|B_{p,k}(\nu,\cdot)|_{\A}^2\bigg].
\end{align}
For the calculation it is more convenient to use
\begin{equation}\label{eq:beta-H-equivalent}
 \Hh_\beta=|T|_{\A,g}^2
 +(\beta-2)\frac{|\nabla s|^2}{Q}|T(\nu,\cdot)|_{\A}^2
 +s^2(\Ric-(n-1)kg)(\nabla s,\nabla s).
\end{equation}
Indeed, $|T|_{\A,\A}^2=|T|_{\A,g}^2+
(p-2)|T(\nu,\cdot)|_\A^2$; combining its coefficient with
$\beta-p$ gives $\beta-2$.

On the regular set, the chain rule and \eqref{eq:gradQ} give
\begin{align*}
 \diver\bigl(s^{2-n-a}|\nabla s|^{p-2}\A\nabla Q^{\beta/2}\bigr)
 ={}&\frac{\beta}{2}Q^{\beta/2-1}
        \diver\bigl(s^{2-n-a}|\nabla s|^{p-2}\A\nabla Q\bigr)\\
 &+\beta(\beta-2)s^{-n-a}|\nabla s|^p Q^{\beta/2-2}
                                   |T(\nu,\cdot)|_\A^2.
\end{align*}
Insert \eqref{eq:base}. The Hessian squares and the Ricci term
combine into $\Hh_\beta$ by \eqref{eq:beta-H-equivalent}, and
the last term of \eqref{eq:base} is multiplied by
$(\beta/2)Q^{\beta/2-1}$. This gives
\begin{align}\label{eq:master-beta}
 \diver\bigl(s^{2-n-a}|\nabla s|^{p-2}\A\nabla Q^{\beta/2}\bigr)
 ={}&\beta s^{-n-a}|\nabla s|^{p-2}Q^{\beta/2-1}\Hh_\beta\notag\\
 &-\frac{\beta(p-2)(n+p-2)k}{4}
       s^{2-n-a}|\nabla s|^{p-2}Q^{\beta/2-1}T(\nu,\nu).
\end{align}
Section~\ref{sec:critical} extends this identity across the
critical set. We next determine exactly when its first density
is nonnegative.

\begin{lemma}\label{lem:beta}
The quadratic form $\Hh_\beta$ is nonnegative under \eqref{eq:ric} for
\begin{equation}\label{eq:beta-range}
 \beta\geq\frac{n-p}{n-1}.
\end{equation}
At every regular point away from the pole it controls a positive multiple of $|T|^2$, including when $\beta=\frac{n-p}{n-1}$. The threshold is sharp for uniform nonnegativity of the
tensor quadratic form over all $\A$-trace-free tensors and
all ratios $|\nabla s|^2/Q\in(0,1)$.
\end{lemma}

\begin{proof}
Use a $g$-orthonormal frame with first vector $\nu$, and let
$\alpha,\gamma\in\{2,\ldots,n\}$ denote tangential indices.
The identity $\tr_{\A}T=0$ reads
\[
 \sum_{\alpha=2}^nT_{\alpha\alpha}=-(p-1)T_{\nu\nu}.
\]
Write the trace-free tangential components as
\[
 \mathring T_{\alpha\gamma}
       =T_{\alpha\gamma}
          +\frac{p-1}{n-1}T_{\nu\nu}\delta_{\alpha\gamma}.
\]
The relevant contractions are
\begin{align*}
 |T|_{\A,g}^2
   &=(p-1)T_{\nu\nu}^2
       +p\sum_{\alpha=2}^nT_{\nu\alpha}^2
       +\sum_{\alpha,\gamma=2}^nT_{\alpha\gamma}^2,\\
 |T(\nu,\cdot)|_{\A}^2
   &=(p-1)T_{\nu\nu}^2+\sum_{\alpha=2}^nT_{\nu\alpha}^2,\\
 \sum_{\alpha,\gamma=2}^nT_{\alpha\gamma}^2
   &=\sum_{\alpha,\gamma=2}^n\mathring T_{\alpha\gamma}^2
       +\frac{(p-1)^2}{n-1}T_{\nu\nu}^2.
\end{align*}
The coefficient $p$ of the mixed square in the first line is
$(p-1)+1$: the two equal components $T_{\nu\alpha}$ and
$T_{\alpha\nu}$ receive the normal and tangential weights,
respectively. The last line uses the orthogonality of the
tangential trace and trace-free parts.
Thus the coefficient of $T_{\nu\nu}^2$ in
$|T|_{\A,g}^2+(\beta-2)|T(\nu,\cdot)|_{\A}^2$ is
\[
 (p-1)+\frac{(p-1)^2}{n-1}+(\beta-2)(p-1)
       =(p-1)\left(\beta-\frac{n-p}{n-1}\right),
\]
and the coefficient of each $T_{\nu\alpha}^2$ is $p+\beta-2$.
Splitting $1=|\nabla s|^2/Q+ks^2/(4Q)$ gives
\begin{align}\label{eq:beta-decomposition}
 \Hh_\beta={}&\frac{|\nabla s|^2}{Q}\bigg[
       \sum_{\alpha,\gamma=2}^n\mathring T_{\alpha\gamma}^2
       +(p+\beta-2)\sum_{\alpha=2}^nT_{\nu\alpha}^2
       +(p-1)\left(\beta-\frac{n-p}{n-1}\right)T_{\nu\nu}^2\bigg]
       \notag\\
 &+\frac{ks^2}{4Q}|T|_{\A,g}^2
       +s^2(\Ric-(n-1)kg)(\nabla s,\nabla s).
\end{align}
At $\beta=(n-p)/(n-1)$,
\[
 p+\frac{n-p}{n-1}-2=\frac{(p-1)(n-2)}{n-1}>0.
\]
All terms in \eqref{eq:beta-decomposition} are therefore
nonnegative when $\beta\geq(n-p)/(n-1)$. On a compact set away
from the pole, $ks^2/(4Q)$ has a positive lower bound. Thus the
term $ks^2|T|_{\A,g}^2/(4Q)$ controls $|T|^2$ on the regular
part, including at the endpoint.

If $\beta<(n-p)/(n-1)$, take $T_{\nu\alpha}=0$ and
$T_{\alpha\gamma}=-(p-1)T_{\nu\nu}\delta_{\alpha\gamma}/(n-1)$
with $T_{\nu\nu}\ne0$. With zero Ricci excess and
$ks^2/(4Q)$ sufficiently small, the negative normal square
dominates the curvature term. This proves the stated
algebraic sharpness.
\end{proof}

The square decomposition has a direct interpretation on a regular level.
For tangent vectors $X,Y$, let
\[
 h(X,Y)=\langle\nabla_X\nu,Y\rangle
       =\frac{\nabla^2s(X,Y)}{|\nabla s|},\qquad
 H_\Sigma=\tr h,\qquad
 \mathring h=h-\frac{H_\Sigma}{n-1}g_\Sigma.
\]
Here $h$ is the second fundamental form with respect to $\nu$.
For a tangential unit vector $e_\alpha$, the equality
$\nabla^2s(\nu,e_\alpha)=\nabla_\alpha|\nabla s|$ follows
by differentiating $|\nabla s|^2$. The definition of $T$ therefore gives
\begin{align}\label{eq:level-tensor}
 T_{\nu\nu}&=s\,\partial_\nu|\nabla s|+\frac{ks^2}{4},\notag\\
 T_{\nu\alpha}&=s\,\nabla_\alpha|\nabla s|,\\
 T_{\alpha\gamma}&=s|\nabla s|h_{\alpha\gamma}
                 -\left(|\nabla s|^2-\frac{ks^2}{4}\right)g_{\alpha\gamma}.
 \notag
\end{align}
Their trace-free tangential part is
$\mathring T_{\alpha\gamma}=s|\nabla s|\mathring h_{\alpha\gamma}$,
and the $\A$-trace equation reads
\[
 0=(p-1)T_{\nu\nu}+s|\nabla s|H_\Sigma
       -(n-1)\left(|\nabla s|^2-\frac{ks^2}{4}\right).
\]
Solving for the normal component gives
\begin{equation}\label{eq:spherical-mean-defect}
 T_{\nu\nu}=-\frac{s|\nabla s|}{p-1}
       \left[H_\Sigma-\frac{n-1}{s|\nabla s|}
                     \left(|\nabla s|^2-\frac{ks^2}{4}\right)\right].
\end{equation}
The first line in \eqref{eq:beta-decomposition} thus measures
the trace-free second fundamental form, the tangential variation
of $|\nabla s|$, and the mean-curvature difference in
\eqref{eq:spherical-mean-defect}. The second line retains the
full tensor square and the radial Ricci excess. This explains
why the endpoint coefficient of the normal square may vanish
without losing rigidity in positive curvature.

Define the quantities explicitly by
\begin{align}
 A_\beta(r)&=r^{1-n}\int_{s=r}|\nabla s|^{p-1}Q^{\beta/2}\da
       +\frac{(n+p-2)k}{4}
          \int_{s<r}s^{2-n}|\nabla s|^{p-2}Q^{\beta/2}\dd,
       \label{eq:A-beta}\\
 K_\beta(r)&=-\frac{\beta(p-2)(n+p-2)k}{4a(p-1)}
       \int_M\min\{r,s\}^a s^{2-n-a}|\nabla s|^{p-2}Q^{\beta/2-1}T(\nu,\nu)\dd,
       \label{eq:K-beta}\\
 \widehat A_\beta(r)&=A_\beta(r)+K_\beta(r),\notag\\
 \widehat V_\beta(r)&=r^{-n}\int_0^r t^{n-1}\widehat A_\beta(t)\,dt.
       \label{eq:V-beta}
\end{align}
The alternative volume average $\widetilde V_\beta$ is given in
\eqref{eq:alternative-volume}. We keep both volume kernels because
they recover different conventional normalizations at $p=2$.

\begin{proof}[\bf Proof of Theorem~\ref{thm:intro-beta}]
Fix $\beta\geq(n-p)/(n-1)$. In particular $\beta>0$.
We divide the integration argument into the steps needed to
identify all coefficients and boundary terms.

\emph{\bf The correction and its derivative.}
On compact sets away from $o$, $Q$ has a positive lower bound,
so the integrability estimates of Lemma~\ref{lem:weights} apply
with any fixed power of $Q$. Near the pole,
\eqref{eq:pole-defects} and \eqref{eq:beta-H-equivalent} give
\begin{equation}\label{eq:beta-pole-estimate}
 \Hh_\beta=O(s^{2\sigma}+s^2),\qquad
 \mathcal D_{p,k}^{(\beta)}=O(s^{2\sigma}+s^2).
\end{equation}
The majorant $s^{2-n}|\nabla s|^{p-2}Q^{\beta/2-1}|T|$ has radial density
$O(s^{1+\sigma})\,ds$. Thus $K_\beta$ is absolutely convergent
and $K_\beta(0)=0$ by dominated convergence.
The kernel derivative is
$a r^{a-1}\mathbf1_{\{s>r\}}$. Integrating that derivative on
compact $r$-intervals, as in Lemma~\ref{lem:correction}, gives
local absolute continuity and
\begin{equation}\label{eq:Kprime-beta}
 K_\beta'(r)=-\frac{\beta(p-2)(n+p-2)k}{4(p-1)}r^{a-1}
    \int_{s>r}s^{2-n-a}|\nabla s|^{p-2}Q^{\beta/2-1}T(\nu,\nu)\dd
\end{equation}
for almost every $r$.

\emph{\bf Exterior integration and cancellation.}
Lemma~\ref{lem:flux} with $f=Q^{\beta/2}$ gives
\[
 A_\beta'(r)=r^{1-n}
       \int_{s=r}|\nabla s|^{p-2}\partial_\nu Q^{\beta/2}\da.
\]
Consequently the flux of $s^{2-n-a}|\nabla s|^{p-2}\A\nabla Q^{\beta/2}$ in the
direction of increasing $s$ is
\[
 (p-1)r^{2-n-a}
       \int_{s=r}|\nabla s|^{p-2}\partial_\nu Q^{\beta/2}\da
       =(p-1)r^{1-a}A_\beta'(r).
\]
The outward normal of $\{s>r\}$ is instead $-\nu$.
Applying \eqref{eq:superlevel-flux} to \eqref{eq:master-beta}
therefore gives, for almost every $r$,
\begin{align}\label{eq:beta-uncorrected-tail}
 (p-1)r^{1-a}A_\beta'(r)
 ={}&-\beta q^{2-2p}
          \int_{s>r}s^{-n-a}\mathcal D_{p,k}^{(\beta)}\dd\notag\\
 &+\frac{\beta(p-2)(n+p-2)k}{4}
       \int_{s>r}s^{2-n-a}|\nabla s|^{p-2}Q^{\beta/2-1}T(\nu,\nu)\dd.
\end{align}
Adding $(p-1)r^{1-a}$ times \eqref{eq:Kprime-beta} cancels
the last line exactly. The scalar normalization is
\[
 \frac{\beta}{p-1}q^{2-2p}
       =\frac\beta p q^{3-2p},
       \qquad q=\frac p{p-1}.
\]
Hence
\begin{equation}\label{eq:tail-beta}
 r^{1-a}\widehat A_\beta'(r)
 =-\frac\beta p q^{3-2p}
       \int_{s>r}s^{-n-a}\mathcal D_{p,k}^{(\beta)}\dd.
\end{equation}

\emph{\bf Representatives and the annular identity.}
Initially \eqref{eq:tail-beta} holds almost everywhere.
The density on its right is locally integrable away from $o$
and is assigned value zero on the critical set. Coarea on the
regular set gives
\begin{equation}\label{eq:beta-slope-density}
 \frac{d}{dr}\bigl(r^{1-a}\widehat A_\beta'(r)\bigr)
 =\frac\beta p q^{3-2p}r^{-n-a}
       \int_{\{s=r\}\cap\{|\nabla s|>0\}}
          \frac{\mathcal D_{p,k}^{(\beta)}}{|\nabla s|}\da
\end{equation}
in distributions, with a right-hand side in $L^1_{\mathrm{loc}}$.
In particular the tail is absolutely continuous on compact
intervals, hence continuous. Since $A_\beta$ and $K_\beta$ are
locally absolutely continuous, \eqref{eq:tail-beta} gives
$\widehat A_\beta\in W^{2,1}_{\mathrm{loc}}\subset C^1$.
We use this representative from now on. The tail identity holds
at every radius. Its difference at $r_1$ and $r_2$ is
\begin{equation}\label{eq:shell-beta}
 [t^{1-a}\widehat A_\beta'(t)]_{r_1}^{r_2}
 =\frac\beta p q^{3-2p}
       \int_{r_1<s<r_2}s^{-n-a}\mathcal D_{p,k}^{(\beta)}\dd.
\end{equation}

\emph{\bf Integration from the pole.}
The pole limits of $A_\beta$ and $K_\beta$ give
$\widehat A_\beta(0)=\omegaN$.
Moreover \eqref{eq:beta-pole-estimate} implies
\[
 \int_{s<r}s^{-n}\mathcal D_{p,k}^{(\beta)}\dd<\infty,
\]
since its radial density is
$O(s^{2\sigma-1}+s)\,ds$.
Integrating \eqref{eq:tail-beta} from $0$ to $r$, and using
Tonelli for the nonnegative defect, gives
\begin{align}\label{eq:beta-kernel}
 \widehat A_\beta(r)-\omegaN
 &=-\frac\beta p q^{3-2p}
       \int_M s^{-n-a}\mathcal D_{p,k}^{(\beta)}
             \left(\int_0^{\min\{r,s\}}t^{a-1}\,dt\right)\dd\notag\\
 &=-\frac\beta{ap}q^{3-2p}
       \left(\int_{s<r}s^{-n}\mathcal D_{p,k}^{(\beta)}\dd
       +r^a\int_{s>r}s^{-n-a}\mathcal D_{p,k}^{(\beta)}\dd\right).
\end{align}
The exterior terms in $r\widehat A_\beta'$ and in
$a(\widehat A_\beta-\omegaN)$ agree by \eqref{eq:tail-beta}
and \eqref{eq:beta-kernel}. Subtraction gives
\[
 r\widehat A_\beta'-a(\widehat A_\beta-\omegaN)
 =\frac\beta p q^{3-2p}
       \int_{s<r}s^{-n}\mathcal D_{p,k}^{(\beta)}\dd.
\]
The derivative of $r^{-a}(\widehat A_\beta-\omegaN)$ is
$r^{-a-1}$ times this difference. We obtain
\begin{equation}\label{eq:inner-beta}
 [r^{-a}(\widehat A_\beta-\omegaN)]'
 =\frac\beta p q^{3-2p}r^{-a-1}
       \int_{s<r}s^{-n}\mathcal D_{p,k}^{(\beta)}\dd.
\end{equation}

\emph{\bf The volume kernel $t^{n-1}$.}
Differentiating \eqref{eq:V-beta} gives
\begin{equation}\label{eq:beta-AV}
 r\widehat V_\beta'=\widehat A_\beta-n\widehat V_\beta,
 \qquad \widehat V_\beta(0)=\frac{\omegaN}{n}.
\end{equation}
Integration by parts, with zero boundary contribution at $t=0$,
and then \eqref{eq:tail-beta} give
\begin{align*}
 \widehat A_\beta-n\widehat V_\beta
 &=r^{-n}\int_0^r t^n\widehat A_\beta'(t)\,dt\\
 &=-\frac\beta p q^{3-2p}r^{-n}
       \int_M s^{-n-a}\mathcal D_{p,k}^{(\beta)}
          \left(\int_0^{\min\{r,s\}}t^{n+a-1}\,dt\right)\dd\\
 &=-\frac\beta{p(n+a)}q^{3-2p}r^{-n}
       \left(\int_{s<r}\mathcal D_{p,k}^{(\beta)}\dd
           +r^{n+a}\int_{s>r}s^{-n-a}
                              \mathcal D_{p,k}^{(\beta)}\dd\right).
\end{align*}
Divide by $r$ and use \eqref{eq:beta-AV}. The resulting identity is
\begin{align*}
 (n+a)\widehat V_\beta'
 ={}&-\frac\beta p q^{3-2p}r^{-n-1}
                      \int_{s<r}\mathcal D_{p,k}^{(\beta)}\dd\\
 &-\frac\beta p q^{3-2p}r^{a-1}
                      \int_{s>r}s^{-n-a}\mathcal D_{p,k}^{(\beta)}\dd.
\end{align*}
The second line is $\widehat A_\beta'$ by
\eqref{eq:tail-beta}. Subtracting proves
\begin{equation}\label{eq:volume-beta}
 [\widehat A_\beta-(n+a)\widehat V_\beta]'
 =\frac\beta p q^{3-2p}r^{-n-1}
       \int_{s<r}\mathcal D_{p,k}^{(\beta)}\dd.
\end{equation}

\emph{\bf The volume kernel $t^{n-3}$.}
The definition of $\widetilde V_\beta$ gives instead
\[
 r\widetilde V_\beta'
       =\widehat A_\beta-(n-2)\widetilde V_\beta,
 \qquad \widetilde V_\beta(0)=\frac{\omegaN}{n-2}.
\]
Here $n\geq3$ ensures convergence at $t=0$. Integration by parts
and then the tail formula yield
\begin{align*}
 \widehat A_\beta-(n-2)\widetilde V_\beta
 &=r^{2-n}\int_0^r t^{n-2}\widehat A_\beta'(t)\,dt\\
 &=-\frac\beta p q^{3-2p}r^{2-n}
       \int_Ms^{-n-a}\mathcal D_{p,k}^{(\beta)}
          \left(\int_0^{\min\{r,s\}}t^{n+a-3}\,dt\right)\dd\\
 &=-\frac\beta{p(n+a-2)}q^{3-2p}r^{2-n}
       \left(\int_{s<r}s^{-2}\mathcal D_{p,k}^{(\beta)}\dd
           +r^{n+a-2}\int_{s>r}s^{-n-a}
                              \mathcal D_{p,k}^{(\beta)}\dd\right).
\end{align*}
After division by $r$ this becomes
\begin{align*}
 (n+a-2)\widetilde V_\beta'
 ={}&-\frac\beta p q^{3-2p}r^{1-n}
                  \int_{s<r}s^{-2}\mathcal D_{p,k}^{(\beta)}\dd\\
 &-\frac\beta p q^{3-2p}r^{a-1}
                  \int_{s>r}s^{-n-a}\mathcal D_{p,k}^{(\beta)}\dd.
\end{align*}
Again the last line is $\widehat A_\beta'$. Thus
\begin{align}\label{eq:alternative-beta-expanded}
 [\widehat A_\beta-(n+a-2)\widetilde V_\beta]'
 &=\frac\beta p q^{3-2p}r^{1-n}
                    \int_{s<r}s^{-2}\mathcal D_{p,k}^{(\beta)}\dd\notag\\
 &=\frac\beta{p-1}r^{1-n}
       \int_{s<r}s^{-2}|\nabla s|^{p-2}
                         Q^{\beta/2-1}\Hh_\beta\dd.
\end{align}
In the last equality we used
$(\beta/p)q^{3-2p}q^{2p-2}=\beta/(p-1)$.
This is precisely \eqref{eq:intro-alternative}. Its interior
integral has near-pole radial density
$O(s^{n-3+2\sigma}+s^{n-1})\,ds$, so it is finite. All other
uses of Tonelli above have nonnegative integrands and the stated
finite values.

\emph{\bf Signs, the endpoint, and equality.}
Lemma~\ref{lem:beta} makes every defect integral nonnegative.
The tail proves that $\widehat A_\beta$ is nonincreasing.
Hence $n\widehat V_\beta(r)\geq\widehat A_\beta(r)$ and
$(n-2)\widetilde V_\beta(r)\geq\widehat A_\beta(r)$. The
derivative formulas for the two averages now give
$\widehat V_\beta'\leq0$ and $\widetilde V_\beta'\leq0$.
The two interior derivatives and the change of the weighted
slope across each shell are nonnegative. Coarea gives continuity
of the interior integrals, so the derivative identities hold at
every positive radius in the range.

If a sublevel defect integral vanishes, continuity gives
$\Hh_\beta=0$ on the regular part of that sublevel. The
positive weight $ks^2/(4Q)$ in \eqref{eq:beta-decomposition}
then gives $T=0$, including at $\beta=(n-p)/(n-1)$.
The sublevel contains a regular punctured neighborhood of
$o$ by \eqref{eq:pole}. Equation~\eqref{eq:gradQ} gives
$Q=1$ there, by the pole limit. The sharp gradient rigidity
theorem gives the round sphere. On the model $T=0$, the
Ricci excess is zero, and $K_\beta=0$, so all these
equalities hold.
\end{proof}

The family also has a first-order correction. Define
\begin{equation}\label{eq:Psi-beta}
 \Psi_\beta(s,Q)=\frac{\beta(p-2)(n+p-2)k}{8}
             \int_1^Q\frac{\tau^{\beta/2-1}}{\tau-ks^2/4}\,d\tau
\end{equation}
on the regular set, and put
\[
 S_\beta=\left((2-a)|\nabla s|^2-
                 \frac{(n+p-2)ks^2}{4}\right)\Psi_\beta
              +s|\nabla s|^2\partial_s\Psi_\beta.
\]
The derivative in $s$ holds $Q$ fixed. In particular
\[
 2|\nabla s|^2\partial_Q\Psi_\beta
       =\frac{\beta(p-2)(n+p-2)k}{4}Q^{\beta/2-1}.
\]
Expanding the divergence with
$\langle s\nabla s,\nabla Q\rangle=2|\nabla s|^2T(\nu,\nu)$
gives
\begin{align*}
 \diver\bigl(s^{3-n-a}|\nabla s|^{p-2}\Psi_\beta\nabla s\bigr)
 ={}&s^{2-n-a}|\nabla s|^{p-2}
     \bigl[S_\beta+2|\nabla s|^2\partial_Q\Psi_\beta T(\nu,\nu)\bigr]\\
 ={}&s^{2-n-a}|\nabla s|^{p-2}
     \left[S_\beta+
        \frac{\beta(p-2)(n+p-2)k}{4}Q^{\beta/2-1}T(\nu,\nu)\right].
\end{align*}
Multiply this identity by $\min\{r,s\}^a$ and integrate by
parts. The kernel gradient is
$a s^{a-1}\nabla s$ on $\{s<r\}$ and zero on $\{s>r\}$.
Rearrangement of \eqref{eq:K-beta} gives the explicit formula
\begin{align}\label{eq:K-beta-first}
 K_\beta(r)=\frac1{p-1}\bigg[&
 \int_{s<r}s^{2-n}|\nabla s|^{p-2}
                 \left(|\nabla s|^2\Psi_\beta+\frac{S_\beta}{a}\right)\dd
 \notag\\
 &+\frac{r^a}{a}\int_{s>r}s^{2-n-a}|\nabla s|^{p-2}S_\beta\dd
 \bigg].
\end{align}
For each fixed $\beta>0$, the powers of the integration variable
in \eqref{eq:Psi-beta} are bounded on compact sets away from the
pole, because $Q$ has a positive lower bound. The proof of
\eqref{eq:psi-bound} therefore bounds $|\Psi_\beta|+|S_\beta|$
by $C_\beta(1+|\log|\nabla s||)$. Near the pole both are
$O(s^\sigma)$. These bounds and Lemma~\ref{lem:weights} justify
the integration by parts, including the vanishing critical-cutoff
and pole boundary terms, exactly with the integrable majorants
displayed in Section~\ref{sec:monotonicity}. Thus
\eqref{eq:K-beta-first} is an equality of absolutely convergent
integrals. At $\beta=p$ all quantities and coefficients in this
section reduce to those of Section~\ref{sec:monotonicity}.

\section{The cases \texorpdfstring{$p=2$ and $k=0$}{p=2 and k=0}, and the equality geometry}
\label{sec:scope}

At $p=2$ we express Manea's quantities in the variable $s$.
Setting $k=0$ gives the differential formulas of \cite{Wang},
whose global form uses decay and flux conditions at infinity.

\begin{proposition}[Exact correspondence with Manea at $p=2$]
\label{prop:Manea-equivalence}
Let $p=2$, and define Manea's radius by
\[
 b_M=\frac2{\sqrt{k}}\arcsin\frac{\sqrt{k}s}{2}.
\]
For a level $b_M=R$, put
\begin{equation}\label{eq:Manea-radius}
 r=\frac2{\sqrt{k}}\sin\frac{\sqrt{k}R}{2},\qquad
 \frac{dr}{dR}=\cos\frac{\sqrt{k}R}{2}.
\end{equation}
On the open range of these parameters, Manea's fixed-exponent
quantities satisfy
\[
 A_M(R)=A(r),\qquad V_M(R)=\widehat V(r)=V(r).
\]
His exponent-family volume quantity is
$V_{M,\beta}(R)=\widetilde V_\beta(r)$. The interior and exterior
derivative formulas of \cite[Sections~4--5]{Manea} agree with the
corresponding identities here after the chain rule in
\eqref{eq:Manea-radius}. In particular, the annular formulas follow
by subtracting the exterior identity at two levels.
\end{proposition}

\begin{proof}
Here $a=n-2$, $q=2$, $\A=I$, and $K_\beta=0$. Moreover
\begin{equation}\label{eq:Manea-pointwise}
 s=\frac2{\sqrt{k}}\sin\frac{\sqrt{k}b_M}{2},\qquad
 \nabla s=\cos\frac{\sqrt{k}b_M}{2}\nabla b_M,
 \qquad G=s^{2-n}.
\end{equation}
For this comparison alone, Manea's notation is
$\operatorname{sn}_k(t)=k^{-1/2}\sin(\sqrt{k}t)$ and
$\operatorname{cs}_k(t)=\cos(\sqrt{k}t)$. Thus
\[
 Q=4\left|\nabla\operatorname{sn}_k(b_M/2)\right|^2
                            +k\operatorname{sn}_k^2(b_M/2).
\]
His full definition of the surface quantity is
\begin{align*}
 A_M(R)=[2\operatorname{sn}_k(R/2)]^{1-n}
       \operatorname{cs}_k(R/2)\int_{b_M=R}Q|\nabla b_M|\da+\frac{nk}{4}\int_{b_M<R}QG\dd.
\end{align*}
The level sets in \eqref{eq:Manea-pointwise} coincide and the
cosine is constant on each level. Substitution therefore gives
\begin{align}\label{eq:Manea-A}
 A_M(R)
 &=r^{1-n}\int_{s=r}Q|\nabla s|\da
                       +\frac{nk}{4}\int_{s<r}s^{2-n}Q\dd
 =A(r).
\end{align}
In particular the factor $r^{1-n}$ in this paper is exactly
$[2\operatorname{sn}_k(R/2)]^{1-n}$ in Manea's parameter.
The accompanying cosine is absorbed by $|\nabla s|$.
The volume term is part of both definitions.

Likewise, Manea's fixed-exponent bulk quantity becomes
\begin{align}\label{eq:Manea-V}
 V_M(R)
 =r^{-n}\int_{s<r}Q\left(|\nabla s|^2-\frac{ks^2}{4}\right)\dd
                       +\frac{k}{4}\int_{s<r}s^{2-n}Q\dd
 =V(r),
\end{align}
which is precisely \eqref{eq:raw-volume} for $p=2$.
It satisfies $rV'=A-nV$ and has pole limit $\omegaN/n$;
integrating this equation also gives
$V=r^{-n}\int_0^rt^{n-1}A(t)\,dt=\widehat V$.

The tensor normalization is just as explicit. Since $v=s^2$,
\[
 \Delta s^2=2n\left(|\nabla s|^2-\frac{ks^2}{4}\right),
 \qquad B_{2,k}=\nabla^2s^2-\frac{\Delta s^2}{n}g=2T.
\]
Manea's quadratic function is $s^2/4=v/4$. Write its full defect as
\[
 D_M=\left|\nabla^2(s^2/4)-\frac{\Delta(s^2/4)}n g\right|^2
       +(\Ric-(n-1)kg)
                       \bigl(\nabla(s^2/4),\nabla(s^2/4)\bigr).
\]
Then
\begin{equation}\label{eq:Manea-defect}
 \Hh=4D_M,\qquad \mathcal D_{2,k}=4\Hh=16D_M.
\end{equation}
Since $q^{3-2p}=1/2$, \eqref{eq:B-product} is
\begin{equation}\label{eq:Manea-product}
 \left(-\Delta+\frac{n(n-2)k}{4}\right)(GQ)
                                      =-8s^{-n}D_M.
\end{equation}
This agrees with Manea's product identity, including its coefficient.
The sharp estimate is the identical inequality $Q\leq1$.

For completeness, applying \eqref{eq:Manea-radius} to the exterior
and volume identities gives
\begin{align}\label{eq:Manea-derivatives}
 \frac{dA_M}{dR}
 &=-8\cos\frac{\sqrt{k}R}{2}\,r^{n-3}
                              \int_{s>r}s^{2-2n}D_M\dd,\notag\\
 \frac{d}{dR}\bigl(A_M-2(n-1)V_M\bigr)
 &=8\cos\frac{\sqrt{k}R}{2}\,r^{-n-1}
                              \int_{s<r}D_M\dd.
\end{align}
Thus $r^{3-n}A'(r)$ equals
$[2\operatorname{sn}_k(R/2)]^{3-n}
 \operatorname{cs}_k(R/2)^{-1}A_M'(R)$.
The shell identity is unchanged after this substitution at both
endpoints. Similarly,
\[
 \frac{d}{dR}\left[r^{2-n}(A_M-\omegaN)\right]
 =8\cos\frac{\sqrt{k}R}{2}\,r^{1-n}
                                  \int_{s<r}s^{-n}D_M\dd.
\]
The logarithmic quantity is the one described after
\eqref{eq:log-identity}, up to its reference constant. These
relations verify all three fixed-exponent normalizations.

For the exponent family, the substitution in
\eqref{eq:Manea-A} works with $Q$ replaced by $Q^{\beta/2}$.
Manea's family volume definition becomes
\begin{align}\label{eq:Manea-beta-volume}
 V_{M,\beta}(R)
 =r^{2-n}\int_{s<r}s^{-2}Q^{\beta/2}
                \left(|\nabla s|^2-\frac{nk s^2}{4(n-2)}\right)\dd
                +\frac{nk}{4(n-2)}\int_{s<r}s^{2-n}Q^{\beta/2}\dd.
\end{align}
Differentiation by coarea cancels the two potential boundary
terms and gives
\[
 r\frac d{dr}V_{M,\beta}(R(r))
       =A_\beta(r)-(n-2)V_{M,\beta}(R(r)),
 \qquad V_{M,\beta}(0)=\frac{\omegaN}{n-2}.
\]
Hence \eqref{eq:Manea-beta-volume} equals
$r^{2-n}\int_0^rt^{n-3}A_\beta(t)\,dt=\widetilde V_\beta$.
In particular, Manea's $V_{M,2}$ in this family is a different
normalization from his fixed-exponent $V_M$.

For the family defect, Manea's trace-free Hessian in
\cite[Theorem~5.10]{Manea} is $B_M:=\nabla^2(s^2/4)-\Delta(s^2/4)g/n=T/2$.
Combining \eqref{eq:beta-decomposition} at $p=2$ with
$\mathring T=s|\nabla s|\mathring h$ gives
\begin{align*}
 \frac{\Hh_\beta}{s^2}
 ={}&|\nabla s|^2\bigl(|\mathring h|^2+\Ric(\nu,\nu)-(n-1)k\bigr)\\
 &+\frac{4}{(n-1)s^2}\left[
 \left(n+(n-1)(\beta-2)\frac{|\nabla s|^2}{Q}\right)|B_M(\nu,\cdot)|^2
 +(n-2)|B_M(\nu,\cdot)^\top|^2\right].
\end{align*}
The coefficient of $|B_M(\nu,\cdot)|^2$ inside the brackets is
Manea's $\widetilde\beta$. At $\beta=(n-2)/(n-1)$ it equals
$nks^2/(4Q)>0$. With $s=2\operatorname{sn}_k(b_M/2)$,
this verifies the coefficients in his square decomposition.
The family derivative in Manea's parameter is
\begin{align*}
 \frac d{dR}\bigl(A_{M,\beta}-2(n-2)V_{M,\beta}\bigr)
 =\beta\cos\frac{\sqrt{k}R}{2}\,r^{1-n}
       \int_{s<r}s^{-2}Q^{\beta/2-1}\Hh_\beta\dd.
\end{align*}
This is \eqref{eq:intro-alternative} at $p=2$, with the integrand
of \cite[Theorem~5.10]{Manea}. The parameter change is strictly
increasing on the open range, so it preserves the monotonicity
signs and the equality case.
\end{proof}

At the level of the definitions in \cite{WW}, taking the weight
constant and setting the effective dimension formally to $m=n$
gives radius $\tfrac12G^{1/(2-n)}=s/2$ and quadratic potential
$s^2/4$. The resulting gradient quantity is $Q$, and the
ordinary Hessian and Ricci terms give $D_M$.

\begin{proposition}[Reduction to the $p$-Green formulas at $k=0$]
\label{prop:flat-equivalence}
Set $k=0$ in the differential identities, and identify $s$ with the
Green radius $b$ of \cite{Wang}. Then $v=s^q=b^q$,
$B_{p,0}$ and $\mathcal D_{p,0}$ are exactly that paper's
anisotropic tensor and full defect. The three fixed-exponent
monotonicity identities have the same quantities and coefficients.
The exponent family reduces algebraically to its
Colding--Minicozzi normalization through $\widetilde V_\beta$.
\end{proposition}

\begin{proof}
When $k=0$, \eqref{eq:v-relations}, \eqref{eq:B-curvature}, and
\eqref{eq:defect} give directly
\begin{align}\label{eq:flat-tensor-dictionary}
 \Delta_pv&=nq^{p-1}|\nabla s|^p,\qquad
 |\nabla v|^p=q^pv|\nabla s|^p,\notag\\
 B_{p,0}&=|\nabla v|^{p-2}\nabla^2v
                                  -\frac{\Delta_pv}{n}\A^{-1},
\end{align}
and
\begin{equation}\label{eq:flat-defect-dictionary}
 \mathcal D_{p,0}=|B_{p,0}|_{\A,\A}^2
       +|\nabla v|^{2p-4}\Ric(\nabla v,\nabla v).
\end{equation}
These are the original definitions, with the same power $v=b^q$;
no conversion from a different potential is necessary.
In particular, \eqref{eq:B-product} becomes
\[
 \diver\bigl(|\nabla G|^{p-2}\A\nabla(G|\nabla s|^p)\bigr)
       =(p-1)a^{p-2}q^{3-2p}s^{-n}\mathcal D_{p,0}.
\]
This is the flat product identity.

All curvature-volume terms and $K_\beta$ vanish. At $\beta=p$,
the quantities reduce to
\[
 A(r)=r^{1-n}\int_{s=r}|\nabla s|^{2p-1}\da=A_p(r),\qquad
 \widehat V(r)=r^{-n}\int_{s<r}|\nabla s|^{2p}\dd=V_p(r).
\]
Since $n+a=q(n-1)$, the three identities are exactly
\begin{align*}
 [A_p-q(n-1)V_p]'(r)
 &=q^{3-2p}r^{-n-1}\int_{s<r}\mathcal D_{p,0}\dd,\\
 [r^{-a}(A_p-\omegaN)]'(r)
 &=q^{3-2p}r^{-a-1}\int_{s<r}s^{-n}\mathcal D_{p,0}\dd,\\
 [t^{1-a}A_p'(t)]_{r_1}^{r_2}
 &=q^{3-2p}\int_{r_1<s<r_2}s^{-n-a}\mathcal D_{p,0}\dd.
\end{align*}
The logarithmic normalization also becomes
$V_\infty(r)=\int_{r_*}^r(A_p(t)-\omegaN)\,dt/t$.

For general $\beta$, the two volume kernels become
\[
 V_\beta=r^{-n}\int_{s<r}|\nabla s|^{p+\beta}\dd,\qquad
 \widetilde V_\beta=r^{2-n}
                            \int_{s<r}s^{-2}|\nabla s|^{p+\beta}\dd.
\]
The second is the volume quantity in the flat exponent family.
To verify its defect as well, let $h$ be the second fundamental
form of a regular level, $H_\Sigma=\tr h$, and
$\mathring h=h-H_\Sigma g_\Sigma/(n-1)$. Substitution of
\eqref{eq:level-tensor} into \eqref{eq:beta-decomposition}, at $k=0$,
gives
\begin{align}\label{eq:flat-defect}
 \frac{|\nabla s|^{p+\beta-4}\Hh_\beta}{s^2}
 =|\nabla s|^{p+\beta-2}\bigg[&|\mathring h|^2+\Ric(\nu,\nu)
       +(p+\beta-2)|\nabla_\Sigma\log|\nabla s||^2\notag\\
 &+\frac{\beta-\frac{n-p}{n-1}}{p-1}
             \left(H_\Sigma-\frac{(n-1)|\nabla s|}{s}\right)^2\bigg].
\end{align}
This is the flat geometric density, usually denoted
$\mathcal E_{p,\beta}$. Indeed,
\[
 \frac{\beta}{p}q^{3-2p}s^{-2}\mathcal D_{p,0}^{(\beta)}
       =\frac{\beta}{p-1}\mathcal E_{p,\beta}.
\]
Thus the family identities have the same exponent, averaging
kernel, and defect coefficient as in \cite{Wang}.
\end{proof}

The global formulas of \cite{Wang} concern complete
$p$-nonparabolic manifolds and use the pole and critical-set
hypotheses and vanishing flux at infinity. The specialization
$k=0$ here is algebraic. Indeed, on a closed manifold the
integral of a distributional divergence is zero, so the
point-source equation $-\Delta_pG=c\delta_o$ with $c>0$ requires
a balancing term. The constants in Lemma~\ref{lem:weights}
also depend on the positive $\Lambda$. For the flat
exponent family, \cite{Wang} proves exact global defect
identities for $\beta>(n-p)/(n-1)$ and obtains monotonicity
and convexity at the endpoint by a limiting argument.

The level-set identities \eqref{eq:level-tensor}--\eqref{eq:spherical-mean-defect}
also describe the geometry of vanishing defect. The tensor $T$,
equivalently $B_{p,k}$ on the regular set, measures
tangential-gradient, umbilicity, and spherical mean-curvature
errors. The Ricci term measures radial curvature excess.
Formula~\eqref{eq:intro-M3} gives their exact weighted energy on
an annulus. On compact regular annuli the weights are bounded
above and below, so this also controls an ordinary $L^2$ norm
of either tensor.

Suppose $T=0$ on a connected open subset of the regular
set. By \eqref{eq:gradQ}, $Q$ is a positive constant there.
Writing this constant as $C$, we have
\[
 \frac12\nabla^2s^2=\left(C-\frac{ks^2}{2}\right)g,
 \qquad
 \nabla^2\left(C-\frac{ks^2}{2}\right)
                   =-k\left(C-\frac{ks^2}{2}\right)g.
\]
Define $t$ by
\[
 s=2\sqrt{C/k}\sin(\sqrt{k}t/2),\qquad 0<t<\pi/\sqrt{k}.
\]
Differentiation gives $ds/dt=\sqrt{C-ks^2/4}$. The identity
$|\nabla s|^2=C-ks^2/4$ therefore gives $|\nabla t|=1$.
The tangential Hessian equation gives
\[
 h=\frac{C-ks^2/2}{s\sqrt{C-ks^2/4}}g_\Sigma
       =\sqrt{k}\cot(\sqrt{k}t)g_\Sigma.
\]
In coordinates following the unit normal flow,
$\partial_tg_\Sigma=2h$. Solving this scalar evolution gives
\begin{equation}\label{eq:local-warping}
 g=dt^2+\frac{\sin^2(\sqrt{k}t)}{k}\,h_0,
\end{equation}
where $h_0$ is a metric independent of $t$ on the local level
fiber. This is the local geometry associated with the spherical
Hessian equation and Obata's characterization \cite{Obata}.
The metric $h_0$ records the intrinsic geometry of a level
fiber. If the closure of the regular region contains $o$,
then the pole limit gives $C=1$. Equality in the sharp
gradient estimate then gives the global round sphere.

The correction $K$ is fixed by its derivative \eqref{eq:Kprime}
and $K(0)=0$. By \eqref{eq:schouten}, its geometric integrand is
a radial component of the conformal tensor defect; by
\eqref{eq:K-first}, it also has a presentation involving only
$s$ and $\nabla s$. Appendix~\ref{app:construction} supplies the
construction and quantitative pole estimates used throughout.

\appendix
\section{Construction and normalization of the singular solution}
\label{app:construction}

We solve the regularized Dirichlet problem outside a ball
about $o$. The barriers give the pole coefficient as the
ball shrinks and remain valid in the limit
$\varepsilon\downarrow0$. Rescaling around $o$ then gives
the estimates for the first two derivatives.

\subsection{Comparison and the tests at zero gradient}
\label{app:viscosity}

For $|e|\leq1$ and a symmetric bilinear form $X$, write
\[
 F(x,u,e,X)=-\tr_g X-(p-2)X(e,e)+\Lambda u.
\]
For a test function $\phi$ with $\nabla\phi\ne0$, take
$e=\nabla\phi/|\nabla\phi|$. At $\nabla\phi=0$, an upper
test satisfies $\min_{|e|=1}F(x,u,e,\nabla^2\phi)\leq0$
and a lower test satisfies
$\max_{|e|=1}F(x,u,e,\nabla^2\phi)\geq0$.
We also use the weaker tests with $|e|\leq1$.
The normalized form of \eqref{eq:regularized} is
\begin{equation}\label{eq:app-Fepsilon}
 F_\varepsilon[u]=-\Delta u-(p-2)
     \frac{\nabla^2u(\nabla u,\nabla u)}
          {\varepsilon^2+|\nabla u|^2}+\Lambda u=0 .
\end{equation}
The principal matrix has eigenvalues in
$[\min\{1,p-1\},\max\{1,p-1\}]$. At a limiting test with zero gradient, the directions in
the regularized tests can have a limit of length at most
one, because they have the form
$\nabla\phi/\sqrt{\varepsilon^2+|\nabla\phi|^2}$. Thus local
uniform limits satisfy the closed-ball tests.

\begin{lemma}\label{lem:app-comparison}
Let $\Omega\Subset M\setminus\{o\}$, let $u$ be a bounded upper
semicontinuous subsolution, and let $v$ be a bounded lower
semicontinuous supersolution with the closed-ball tests.
If the upper boundary trace of $u$ is at most the lower
boundary trace of $v$, then $u\leq v$ in $\Omega$.
\end{lemma}

\begin{proof}
Suppose $m=\sup_\Omega(u-v)>0$. Extend $u$ and $v$ by
their boundary traces and maximize
$u(x)-v(y)-d(x,y)^4/(4t)$ on $\overline\Omega^2$. At a
maximizing pair $(x_t,y_t)$ its value is at least $m$, so
$d_t=d(x_t,y_t)\to0$ by boundedness. By semicontinuity,
every limit pair has the form $(x,x)$ with $u(x)-v(x)\geq m$.
The boundary order forces $x\in\Omega$. Since
$u(x)-v(x)\leq m$, semicontinuity also gives $d_t^4/t\to0$.
The pairs are therefore interior for small $t$.
For $x_t\ne y_t$, the theorem on sums \cite{CIL,AFS} gives
test gradients related by parallel transport $P_t$ from
$x_t$ to $y_t$. The jet Hessians satisfy
\begin{equation}\label{eq:app-jet-bound}
 X_t-P_t^*Y_t\leq C d_t^4 g/t .
\end{equation}
Indeed, in directions $(w,P_tw)$ the first variation of $d^2$
vanishes and its second variation is $O(d_t^2)|w|^2$.
The quartic penalty thus has paired second variation
$O(d_t^4/t)|w|^2$ and Hessian norm $O(d_t^2/t)$.
Taking $t$ as the matrix parameter in the theorem on sums
also gives $O(d_t^4/t)$ for the squared-Hessian error.
The principal matrices agree after transport, so subtraction
of the tests gives $\Lambda(u(x_t)-v(y_t))\leq C d_t^4/t$,
contrary to the positive maximum. For $x_t=y_t$, the penalty
has zero gradient and zero Hessian. The jet bounds
$X_t\leq0\leq Y_t$ then give
$\Lambda u(x_t)\leq0\leq\Lambda v(y_t)$, again a contradiction.
\end{proof}

\paragraph{From closed-ball tests to unit-direction tests.}
Let $u>0$ be a $C^1$ solution with the closed-ball tests. Suppose
a zero-gradient upper test $\phi$ at $x_0$ violates the
unit-direction test. Write $X=\nabla^2\phi(x_0)$. Then
$F(x_0,u,e,X)>0$ for all $|e|=1$. For each such $e$ the
function $F(x_0,u,re,X)$ is affine in $r^2$, so the
closed-ball test forces $F(x_0,u,0,X)\leq0$.
For a violating lower test the corresponding signs are
$F(x_0,u,e,X)<0$ and $F(x_0,u,0,X)\geq0$. In each case
the strict sign of $F(x_0,u,e,X)-F(x_0,u,0,X)=-(p-2)X(e,e)$
for all unit $e$ implies that $X$ is definite.

In local coordinates, make the contact strict by a quartic
perturbation with the appropriate sign. Since $D\phi(x_0)=0$,
the coordinate Hessian $D^2\phi(x_0)$ is also invertible.
On a small closed ball about $x_0$, strictness ensures that
$u-\phi-\xi\cdot x$ attains its maximum or minimum, as
appropriate, at an interior point for every small $\xi$.
After adding a constant, the tilted function is a test
there. By continuity, the strict violation for all unit
directions persists near $x_0$, also for the small tilts.
The closed-ball test at the extremum can therefore hold
only when $D\phi=-\xi$. Choose the ball within an
inverse-function neighborhood of $D\phi$. As $\xi$ varies
near zero, these contact points fill a neighborhood of
$x_0$. At each of them $Du=0$, by differentiability of $u$.
This would make $u$ a positive constant near $x_0$.
Testing from above by that constant gives $\Lambda u\leq0$,
a contradiction.

\subsection{Uniform interior estimates}
\label{app:regularity}

\begin{lemma}\label{lem:app-C1}
Suppose $u_\varepsilon$ is smooth on $U$ and satisfies
\[
 \Delta u_\varepsilon+(p-2)
   \frac{\nabla^2u_\varepsilon(\nabla u_\varepsilon,\nabla u_\varepsilon)}
        {\varepsilon^2+|\nabla u_\varepsilon|^2}=f_\varepsilon,
 \qquad \|u_\varepsilon\|_\infty+\|f_\varepsilon\|_\infty\leq C_0 .
\]
For $0<\varepsilon\leq1$ and $K\Subset U$, the $C^{1,\alpha}(K)$
norms are uniformly bounded for some $\alpha>0$. The constants
are uniform under common normal-coordinate bounds and an
interior chart radius bounded away from zero.
\end{lemma}

\begin{proof}
On the product with $(-1,1)$ and metric $g+dz^2$, set
$u(x,z)=u_\varepsilon(x)+\varepsilon z$. Its squared gradient
is $\varepsilon^2+|\nabla u_\varepsilon|^2$, and its Hessian
has only the $x$-components $\nabla_g^2u_\varepsilon$.
Hence $u$ solves the normalized $p$-Poisson equation with
right-hand side $f_\varepsilon(x)$. We prove an interior
estimate for this equation on the product and restrict to $z=0$.

\emph{Affine approximation in a chart.}
For a metric $h$, write the principal matrix as
\[
 C_h(\xi)=h^{-1}
       +(p-2)\frac{(h^{-1}\xi)\otimes(h^{-1}\xi)}{|\xi|_h^2},
 \qquad |\xi|_h^2=h^{ij}\xi_i\xi_j ,
\]
for nonzero covectors $\xi$. For some $\theta\in(0,1/2)$,
$\alpha\in(0,1)$, and $\delta>0$, suppose that
$\|w\|_{L^\infty(B_1)}\leq1$, $\|h-I\|_\infty\leq\delta$,
and
\[
 \bigl|C_h(Dw+\zeta):D^2w\bigr|\leq\delta(1+|Dw|)
\]
in the viscosity sense, with the unit-direction envelopes
at zero shifted gradient. Then there is an affine $\ell$
with bounded slope and
$\|w-\ell\|_{L^\infty(B_\theta)}\leq\theta^{1+\alpha}$,
uniformly in the shift $\zeta$.

To prove the claim, suppose it fails along a sequence with
$\delta\to0$. The Pucci inequalities with bounded drift give
uniform interior H\"older bounds \cite{CC}, hence local uniform
convergence along a subsequence. If the shifts are bounded,
we pass to a limit shift and obtain the homogeneous shifted
Euclidean equation by viscosity stability. Its solutions
have a $C^{1,\alpha_0}$ estimate independent of the shift
by \cite[Lemma~3.2]{APR}. If the shifts are unbounded, pass to
a subsequence of their unit directions. The shift dominates
each fixed test gradient and the limit solves a constant
coefficient elliptic equation. In both cases choose $\alpha$
below the interior exponent and $\theta$ small enough that
the limit has an affine approximation on $B_\theta$ with
error at most $\theta^{1+\alpha}/2$. The same affine function
approximates the sequence with error at most
$\theta^{1+\alpha}$ for large indices, a contradiction.

\emph{Iteration in normal coordinates.}
Rescale a ball of small radius $R$ to $B_1$ and divide the
solution by a fixed constant to obtain $U$ with
$\|U\|_\infty\leq1$. In the rescaled coordinates the metric
differs from $I$ by $O(R^2|y|^2)$, the connection coefficients
are $O(R^2|y|)$, and the right-hand side is $O(R^2)$.
Set $r_j=\theta^j$. If an affine function
$\ell_j=c_j+b_j\cdot y$ satisfies
$\|U-\ell_j\|_{L^\infty(B_{r_j})}\leq r_j^{1+\alpha}$,
apply the preceding claim to
\[
 w_j(y)=\frac{U(r_j y)-\ell_j(r_j y)}{r_j^{1+\alpha}},
 \qquad \zeta_j=r_j^{-\alpha}b_j .
\]
The second derivatives scale by $r_j^{\alpha-1}$.
After division by this factor, the right-hand side is
$O(R^2r_j^{1-\alpha})$. The connection term is bounded by
$CR^2(r_j^2|Dw_j|+r_j^{2-\alpha}|b_j|)$, since
$DU(r_j y)=b_j+r_j^\alpha Dw_j(y)$. The affine
approximation to $w_j$ gives $\ell_{j+1}$ with error
at most $r_{j+1}^{1+\alpha}$ and
$|b_{j+1}-b_j|\leq C r_j^\alpha$. Starting with $\ell_0=0$,
these increments give a uniform bound on $b_j$, so we
can choose $R$ small enough for the affine step at every
scale. The slopes converge to the gradient, with a
remainder of order $r_j^\alpha$. At two nearby centers
the affine functions differ by $O(r_j^{1+\alpha})$ on a
common ball of comparable radius, and their slopes
differ by $O(r_j^\alpha)$. A coordinate change contributes
an error of order $r_j^2$ after taking its affine part.
This proves the uniform $C^{1,\alpha}$ estimate.
\end{proof}

\subsection{Barriers and the regularized construction}
\label{app:barriers}

\paragraph{Fixing the pole coefficient.}
For $0<\sigma<\min\{2,a\}$ put
$\phi_\pm(\rho)=\rho^{-a}\pm\rho^{-a+\sigma}$.
Their radial derivatives are negative near $o$. The radial
part of the normalized operator is
$(p-1)\phi''+\Delta\rho\,\phi'$, and
$\Delta\rho=(n-1)/\rho+O(\rho)$. By $(p-1)(a+1)=n-1$,
the Euclidean radial part vanishes on $\rho^{-a}$ and equals
$-(p-1)\sigma(a-\sigma)\rho^{-a+\sigma-2}$
on $\rho^{-a+\sigma}$. Thus in the sign of
\eqref{eq:app-Fepsilon},
\[
 F_\varepsilon[\phi_\pm]
 =\pm(p-1)\sigma(a-\sigma)\rho^{-a+\sigma-2}
    +O(\rho^{-a})+O(\varepsilon^2\rho^a).
\]
The regularization adds
$(p-2)\varepsilon^2\phi_\pm''/(\varepsilon^2+|\phi_\pm'|^2)$
to the operator. Here $\phi_\pm''=O(\rho^{-a-2})$
and $|\phi_\pm'|$ is comparable to $\rho^{-a-1}$. Since
$\sigma<2$, the leading term fixes the sign in a common
small ball for all $0<\varepsilon\leq1$.
Cut off the upper barrier smoothly inside the ball and add
a positive constant. Its contribution to $F_\varepsilon$
is $\Lambda$ times the constant and dominates the bounded
terms on the transition region if the constant is large.
For the lower barrier take $\max\{\phi_--C,0\}$, with $C$
large enough that it vanishes near the edge, and extend it
by zero. The maximum of the two subsolutions is a
subsolution. The resulting ordered barriers $G_-\leq G_+$
satisfy
\begin{equation}\label{eq:app-pole-C0}
 G_\pm=\rho^{-a}\bigl(1+O(\rho^\sigma)\bigr)
 \quad\text{near }o .
\end{equation}
The signs of the $\rho^{-a+\sigma}$ terms give
$G_-\leq\delta^{-a}\leq G_+$ on small spheres $\rho=\delta$.

\paragraph{Solving the regularized Dirichlet problem.}
Fix a small $\delta>0$ and $0<\varepsilon\leq1$.
Prescribe $u=\delta^{-a}$ on the smooth sphere
$\partial B_\delta(o)$ and solve \eqref{eq:app-Fepsilon}
on the complement of the ball. Use the continuity method
with potential $\vartheta\Lambda$, $0\leq\vartheta\leq1$.
Comparison with constants bounds $u$ between $0$ and
$\delta^{-a}$. For the boundary gradient, if $d$ is the
inward distance from the boundary, use the lower barrier
$\delta^{-a}-D(1-e^{-Bd})$ in a collar. The normal second derivative is $DB^2e^{-Bd}$ and the
tangential trace is $-DB e^{-Bd}\Delta d$. By ellipticity
the normalized second-order expression is at least
$DB e^{-Bd}(\min\{1,p-1\}B-\|\Delta d\|_\infty)$.
Choose $B$ to make the bracket positive, and then choose
$D$ so that the expression dominates
$\vartheta\Lambda\,\delta^{-a}$ throughout the collar
and the barrier is nonpositive at its inner edge.
Comparison with the lower barrier and the upper constant
$\delta^{-a}$ bounds the normal derivative. The tangential
derivatives vanish on the boundary.

At an interior maximum of $\varepsilon^2+|\nabla u|^2$
the left side of \eqref{eq:epsilon-bochner} is nonpositive,
and the term involving $\nabla^2u(\nabla u,\nabla u)$
vanishes since it equals
$\langle\nabla u,\nabla|\nabla u|^2\rangle/2$.
All remaining terms on the right, with $\Lambda$ replaced
by $\vartheta\Lambda$, are nonnegative. The Ricci term is
strictly positive if $\nabla u\ne0$. Hence the maximum of
$|\nabla u|$ is bounded by its boundary maximum.
For fixed $\varepsilon,\delta$, these height and gradient
bounds give the quasilinear boundary estimates and
closedness for the continuity method
\cite[Chapters~13 and 15]{GT}. The solution at
$\vartheta=0$ is constant. Openness follows from
invertibility of the elliptic linearization with
Dirichlet data and proper zeroth-order term.

\paragraph{The two limits.}
Comparison traps the Dirichlet solutions between $G_-$ and
$G_+$ for all sufficiently small $\delta$. For fixed $\varepsilon$, Lemma~\ref{lem:app-C1} and interior
Schauder estimates give a subsequence as $\delta\downarrow0$
that converges smoothly on compact subsets of $M\setminus\{o\}$
to a solution $G_\varepsilon$.
The barriers and the minimum principle give $G_\varepsilon>0$.
The same interior lemma gives precompactness in $C^1_{\rm loc}$
as $\varepsilon\downarrow0$. Every limit solves the
closed-ball equation and has $\rho^aG\to1$ by the barriers.
It is nonnegative and positive near $o$, so the strong
minimum principle for the Pucci inequalities gives $G>0$.
The zero-gradient test argument in Appendix~\ref{app:viscosity}
now shows that it solves \eqref{eq:normalized} with the
unit-direction tests.

For two positive solutions $G_1,G_2$ with pole coefficient
$1$ and any $\eta>0$, we have $G_1\leq(1+\eta)G_2$
on all sufficiently small spheres about $o$. The equation is
homogeneous, so Lemma~\ref{lem:app-comparison} gives the
same inequality outside each sphere. Letting $\eta\downarrow0$
and interchanging the solutions proves uniqueness. Thus every
subsequence of the precompact family has the same limit, and
$G_\varepsilon\to G$ locally in $C^1$. Where $\nabla G\ne0$,
the coefficients of the regularized equation have uniform
H\"older bounds from Lemma~\ref{lem:app-C1}, with gradients
bounded away from zero. Interior Schauder estimates give
local $C^2$ convergence, and elliptic bootstrapping gives
smoothness of $G$ there. For each allowed $\sigma$, the
Dirichlet solutions are trapped by the corresponding
barriers for sufficiently small $\delta$. Their value
estimate \eqref{eq:app-pole-C0} therefore passes to $G$ for
every such $\sigma$.

\subsection{The first two derivatives at the pole}
\label{app:pole}

Use normal coordinates and fix an annulus in the rescaled
variable $y$. Put
$U_r(y)=r^aG(\exp_o(ry))$, $g_r=g_{ij}(ry)\,dy^i dy^j$ and
$h(y)=|y|^{-a}$. The value estimate above gives
$U_r-h=O(r^\sigma)$, while $g_r-I=O(r^2)$ in $C^{2,\alpha}$.
For $U_{r,\varepsilon}=r^aG_\varepsilon(\exp_o(ry))$,
the rescaled right-hand side is $r^2\Lambda U_{r,\varepsilon}$
and the regularization parameter is $\varepsilon r^{a+1}$.
The barriers bound $U_{r,\varepsilon}$ uniformly on the
annulus. Lemma~\ref{lem:app-C1} gives uniform $C^{1,\alpha}$
bounds on smaller annuli, which pass to $U_r$ as
$\varepsilon\downarrow0$. The value estimate and
compactness now give $U_r\to h$ in $C^1$. Since $Dh$ is
bounded away from zero there, the segments from $Dh$ to
$DU_r$ stay away from zero for small $r$.

The function $h$ solves the Euclidean homogeneous normalized
equation. For $w_r=U_r-h$, the second-order term in the
difference, evaluated in the same metric $g_r$, is
\[
 C_{g_r}(DU_r):D^2w_r+
        \bigl(C_{g_r}(DU_r)-C_{g_r}(Dh)\bigr):D^2h .
\]
Integrating the derivative of $C_{g_r}$ along the gradient
segment makes the second term linear in $Dw_r$. The connection term is handled in the same way. Evaluating
the equation at $h$ in $g_r$ gives a residual
$\mathcal R_r$ with $\|\mathcal R_r\|_{C^{0,\alpha}}\leq Cr^2$,
since $g_r-I=O(r^2)$ and the potential is $r^2\Lambda h$.
Thus $w_r$ satisfies
\[
 C_{g_r}(DU_r):D^2w_r+b_r\cdot Dw_r-r^2\Lambda w_r
       =-\mathcal R_r .
\]
The uniform $C^{1,\alpha}$ bounds for $U_r$ and the
separation of the gradient segments from zero give uniform
$C^{0,\alpha}$ bounds for the coefficients. The principal
matrix is uniformly elliptic. Interior Schauder estimates
and the value bound on $w_r$ give
$\|w_r\|_{C^{2,\alpha}}\leq C(r^\sigma+r^2)$ on smaller
annuli. Scaling back and using the normal
coordinate expansion of $\nabla^2\rho$ gives
\begin{align}\label{eq:app-G-derivatives}
 G&=\rho^{-a}(1+O(\rho^\sigma)),\notag\\
 \nabla G&=-a\rho^{-a-1}\nabla\rho+O(\rho^{-a-1+\sigma}),\\
 \nabla^2G&=a\rho^{-a-2}\bigl((a+2)d\rho\otimes d\rho-g\bigr)
                      +O(\rho^{-a-2+\sigma}).\notag
\end{align}
The first two estimates give $s/\rho=1+O(\rho^\sigma)$ and
$\nabla s-\nabla\rho=O(\rho^\sigma)$. In the identity
\[
 \tfrac12\nabla^2s^2=-\frac{1}{a}G^{-1-2/a}\nabla^2G
       +\frac{a+2}{a^2}G^{-2-2/a}\,dG\otimes dG ,
\]
the two leading radial terms cancel, leaving $g+O(\rho^\sigma)$.
This proves the remaining assertions of
Proposition~\ref{prop:construction}.

\section*{Statements and Declarations}

\noindent\textbf{Funding.}
This work was supported by the Fundamental Research Program
of Shanxi Province (Grant No. 202303021211001).

\smallskip
\noindent\textbf{AI assistance.}
The author formulated the research questions. ChatGPT
assisted with parts of the proofs and with revision of
the manuscript. The author takes responsibility for
the mathematical arguments and the final text.

\bigskip
\begin{flushleft}
Yu-Zhao Wang, School of Mathematics and Statistics, Shanxi University,
Taiyuan, 030006, Shanxi, China\\
Email: \href{mailto:wangyuzhao@sxu.edu.cn}{wangyuzhao@sxu.edu.cn}
\end{flushleft}

\end{document}